\documentclass[11pt]{article}

\usepackage{comment}
\usepackage[a4paper,margin=25mm]{geometry}
\usepackage{amsmath,amssymb,amsthm,booktabs,hyperref, parskip, standalone}
\usepackage[capitalise]{cleveref}

\usepackage{tikz}
\usetikzlibrary{arrows.meta,positioning}

\crefname{conjecture}{Conjecture}{Conjectures}
\Crefname{conjecture}{Conjecture}{Conjectures}
\crefformat{conjecture}{Conjecture~#2#1#3}

\makeatletter
\def\thm@space@setup{%
  \thm@preskip=8pt plus 2pt minus 2pt
  \thm@postskip=8pt plus 2pt minus 2pt
}
\makeatother

\usepackage{tikz}
\usetikzlibrary{decorations.pathreplacing,decorations.markings,arrows.meta}
\newtheorem{theorem}{Theorem}
\newtheorem*{theorem*}{Theorem}
\newtheorem{conjecture}[theorem]{Conjecture}

\newtheorem{proposition}[theorem]{Proposition}
\newtheorem{lemma}[theorem]{Lemma}
\newtheorem{claim}[theorem]{Claim}

\newenvironment{proofc}
{\begin{proof}[Proof of Claim]}
{\end{proof}}

\definecolor{positive}{HTML}{19734A}
\definecolor{negative}{HTML}{AA3137}
\definecolor{valueblue}{HTML}{164C91}
\definecolor{degreeink}{HTML}{87551D}
\definecolor{degreefill}{HTML}{FFF3DB}

\newcommand{\Z}{\mathbb Z}

\title{Every flow-admissible signed graph has a nowhere-zero 8-flow}
\author{
Henry Echeverr\'ia\footnote{Instituto de Ingenier\'ia Matem\'atica-CIMFAV, Universidad de Valpara\'iso, Chile.
Email: {\tt henry.echeverria@postgrado.uv.cl}. Supported by ANID BECAS/DOCTORADO NACIONAL 21231147.
}
\and 
Owen Henderschedt\footnote{Department of Mathematics, Iowa State University, Ames, IA, U.S.A.
  Email: {\tt owenhen@iastate.edu}.}}

\date{}

\begin{document}
\maketitle

\begin{abstract}
In 1983, Bouchet conjectured that every flow-admissible signed graph admits a nowhere-zero integer $6$-flow. The previous best bound of $9$ is due to Han, Li, Luo, and Zhou. We prove that every flow-admissible signed graph admits a nowhere-zero integer $8$-flow. Our proof uses Tutte's factor theorem to lift $\mathbb{Z}_6$-flows on auxiliary signed graphs to integer flows with prescribed values on certain cut edges. This lifting argument may be of independent interest. In particular, it gives a new 3-page proof that every $3$-edge-connected flow admissible signed graph has a nowhere zero $8$-flow.
\end{abstract}

\section{Introduction}

All graphs in this paper are finite and may contain loops and multiple edges. For general terms not defined here, see ~\cite{BM, RW}.

A \emph{signed graph} is a graph $G$ together with a function $\sigma\colon E(G)\to\{-1,1\}$. An edge $e$ is \emph{positive} if $\sigma(e)=1$ and \emph{negative} if $\sigma(e)=-1$. A \emph{bidirection} of $G$ assigns a direction to each end of each edge. A positive edge has one end directed toward its vertex and the other directed away from its vertex. A negative edge has both ends directed toward their respective vertices or both ends directed away from their respective vertices.

Fix a bidirection of $G$. For a function $\varphi\colon E(G)\to\mathbb{Z}$, an end of an edge $e$ \textit{contributes} $\varphi(e)$ at its vertex if it is directed away from that vertex and $-\varphi(e)$ if it is directed toward that vertex. We call $\varphi$ an \emph{integer flow} if the sum of the contributions at each vertex is zero, counting both ends of a loop. For an integer $k\ge 2$, a \emph{nowhere-zero integer $k$-flow} is an integer flow $\varphi$ such that $\varphi(e)\in \{\pm 1,\dots , \pm (k-1)\}$ for every $e\in E(G)$. A signed graph is \emph{flow-admissible} if it admits a nowhere-zero integer flow.

In 1983, Bouchet~\cite{Bouchet1983} proposed the following conjecture.

\begin{conjecture}[Bouchet]\label{conj:6flow}
Every flow-admissible signed graph has a nowhere-zero integer $6$-flow.
\end{conjecture}

Bouchet proved in the same paper that every flow-admissible signed graph admits a nowhere-zero integer $216$-flow. Z\'yka~\cite{Zyka1987} reduced this bound to $30$, and DeVos~\cite{DeVos12} subsequently reduced it to $12$. DeVos, Li, Lu, Luo, Zhang, and Zhang~\cite{D} obtained the bound $11$, which Han, Li, Luo, and Zhou~\cite{HLLZ} recently improved to $9$. Bouchet's conjecture has been proved for several classes of signed
graphs, including \(6\)-edge-connected signed graphs~\cite{XZ}, signed series-parallel graphs~\cite{KR}, and signed graphs without long barbells~\cite{LLSSZ}. More recently, Nurse~\cite{N} proved the conjecture for cyclically \(5\)-edge-connected cubic signed graphs.

Luo, M\'a\v{c}ajov\'a, \v{S}koviera, and Zhang~\cite{LMSZ} proved that every flow-admissible signed graph whose underlying unsigned graph admits a nowhere-zero $4$-flow admits a nowhere-zero integer $8$-flow. For $3$-edge-connected flow-admissible signed graphs, DeVos, Nurse, and \v{S}\'amal~\cite{DNS} proved that a nowhere-zero integer $8$-flow always exists. Our main theorem extends their result to all flow-admissible signed graphs.

\begin{theorem}\label{main}
Every flow-admissible signed graph has a nowhere-zero integer $8$-flow.
\end{theorem}

A Lean formalization of the proof of \cref{main} is available in~\cite{EHLean}.

For brevity, we use the result of DeVos et al.\ for the $3$-edge-connected case at the start of the proof of \cref{main}. However, the methods we develop also give a much shorter $3$-page proof that every $3$-edge-connected flow-admissible signed graph admits a nowhere-zero integer $8$-flow. We give this proof in Appendix~\ref{appendix-3ec}.

To prove \cref{main}, we will start with a group-valued flows guaranteed by the following theorem of DeVos et al.~\cite{D} and modify them to construct the integer $8$-flows that we need. 

\begin{theorem}[DeVos et al. {\cite[Theorem~1.3]{D}}]\label{thm:DeVosetal}
    Every flow-admissible signed graph has a balanced nowhere-zero $\Z_2\times\Z_3$-flow denoted by $(f_1,f_2)$. The flow is \emph{balanced} if the support of $f_1$, contains an even number of negative edges.
\end{theorem}

Our main theorem also has a consequence for the relation between
modular flows and integer flows. Han, Li, Lu, and Luo formulated
the following conjecture.

\begin{conjecture}[{\cite[Conjecture~6.1]{HLLL}}]
\label{conj:modular-to-integer}
Let \(k\geq 2\) be an integer. Every flow-admissible signed graph
that has a nowhere-zero \(\mathbb{Z}_k\)-flow also has a
nowhere-zero integer \((k+2)\)-flow.
\end{conjecture}
The case \(k=2\) follows from the \(4\)-flow theorem for signed
Eulerian graphs of M\'a\v{c}ajov\'a and \v{S}koviera~\cite{MS2017}.
DeVos et al.~\cite[Theorem~3.2]{D} proved \cref{conj:modular-to-integer} when \(k=3\), and
Han, Li, Lu, and Luo~\cite[Theorem~1.7(2)]{HLLL} proved the case
\(k=5\) when $G$ is bridgeless.

The \(9\)-flow theorem of Han, Li, Luo, and Zhou~\cite{HLLZ}
implies \cref{conj:modular-to-integer} for every \(k\geq 7\).
Our \cref{main} extends this range to \(k\geq 6\), since a
nowhere-zero integer \(8\)-flow is also a nowhere-zero integer
\((k+2)\)-flow whenever \(k\geq 6\).

The remainder of the paper is organized as follows. In \cref{sec:prelim}, we introduce the definitions and notation needed for the proof of \cref{main} and state the two key lemmas. In \cref{sec:outline}, we outline the proofs of these lemmas and explain how we use them to prove \cref{main}. We then prove the two key lemmas in \cref{sec:lemma2} and  \cref{sec:lemma1} respectively. Finally, we prove \cref{main} in \cref{sec:mainproof}.

\section{Preliminaries and Definitions}\label{sec:prelim}

By the result of DeVos, Nurse, and \v{S}\'amal~\cite{DNS}, every $3$-edge-connected flow-admissible signed graph admits a nowhere-zero integer $8$-flow. Thus, any connected counterexample to \cref{main} has an edge cut of size one or two. We use these cuts to choose a family of pairwise disjoint vertex sets. We will construct flows on the chosen sets and on the components that remain after deleting them, in an order that ensures the flows agree on their common edges. The following definitions and notation will be used throughout the entirety of the paper.

Let $G$ be a connected graph. For $X\subseteq V(G)$, let $\partial(X)$ denote the set of edges of $G$ with exactly one endpoint in $X$. Let $X^+$ be the subgraph obtained from $G[X]$ by adding the edges of $\partial(X)$ together with their endpoints outside $X$.

A nonempty proper subset $P$ of $V(G)$ is a \emph{cut-piece of $G$} if $|\partial(P)|\in\{1,2\}$ and no nonempty proper subset $P'$ of $P$ satisfies $|\partial(P')|\in\{1,2\}$. A \emph{cut-piece partition of $G$} is a partition $(P_1,\ldots,P_m,R_1,\ldots,R_k)$ of $V(G)$ in which $P_1,\ldots,P_m$ form a maximal family of pairwise disjoint cut-pieces of $G$ and $R_1,\ldots,R_k$ are the vertex sets of the components of $G-\bigcup_{i=1}^m P_i$. We allow $k=0$, in which case the cut-pieces themselves partition $V(G)$.

\begin{figure}[h!]
    \centering
    \begin{tikzpicture}[
    x=1.12cm, y=1.12cm,
    edge/.style={draw=black, line width=0.85pt},
    component/.style={circle, draw, fill=black!6, line width=0.65pt,
                      minimum size=6mm, inner sep=0pt},
    piece/.style={rectangle, rounded corners=1pt, draw, fill=white,
                  line width=0.55pt, minimum width=6.8mm,
                  minimum height=4.6mm, inner sep=1pt},
    heading/.style={font=\sffamily\bfseries}
]

\begin{scope}
    \coordinate (r1) at (0,2.28);
    \coordinate (r2) at (3.32,2.28);
    \coordinate (r3) at (3.32,0);
    \coordinate (r4) at (0,0);
    \node[heading] at (1.66,4.24) {Cut-piece graph $Q$};

    \draw[edge] (r1) .. controls (0.78,3.99) and (2.54,3.99) .. (r2)
        node[piece,pos=.34] {$P_1$} node[piece,pos=.66] {$P_2$};
    \draw[edge] (r1) -- (r2) node[piece,midway] {$P_3$};
    \draw[edge] (r2) -- (r3) node[piece,midway] {$P_4$};
    \draw[edge] (r3) -- (r4) node[piece,midway] {$P_5$};
    \draw[edge] (r4) -- (r1) node[piece,midway] {$P_6$};
    \draw[edge] (r1) -- (r3) node[piece,midway] {$P_7$};
    \draw[edge] (r4) .. controls (-2.17,0.50) and (-1.55,-2.10) .. (r4)
        node[piece,pos=.31] {$P_8$} node[piece,pos=.71] {$P_9$};
    \draw[edge] (r3) -- (4.77,-1.25)
        node[piece,pos=.51] {$P_{10}$} node[piece,at end] {$P_{11}$};

    \foreach \i in {1,...,4}
        \node[component] at (r\i) {$R_{\i}$};
\end{scope}

\begin{scope}[xshift=8.9cm]
    \coordinate (s1) at (0,2.28);
    \coordinate (s2) at (3.32,2.28);
    \coordinate (s3) at (3.32,0);
    \coordinate (s4) at (0,0);
    \node[heading] at (1.66,4.24) {Suppressed multigraph $Q_R$};

    \draw[edge] (s1) .. controls (0.78,3.99) and (2.54,3.99) .. (s2);
    \draw[edge] (s1) -- (s2) -- (s3) -- (s4) -- cycle;
    \draw[edge] (s1) -- (s3);
    \draw[edge] (s4) .. controls (-2.17,0.50) and (-1.55,-2.10) .. (s4);

    \foreach \i in {1,...,4}
        \node[component] at (s\i) {$R_{\i}$};
\end{scope}
\end{tikzpicture}
    \caption{And example of a cut-piece graph $Q$ (left) and the restriction to $Q_R$ (right)}
    \label{fig:cut-piece-example}
\end{figure}
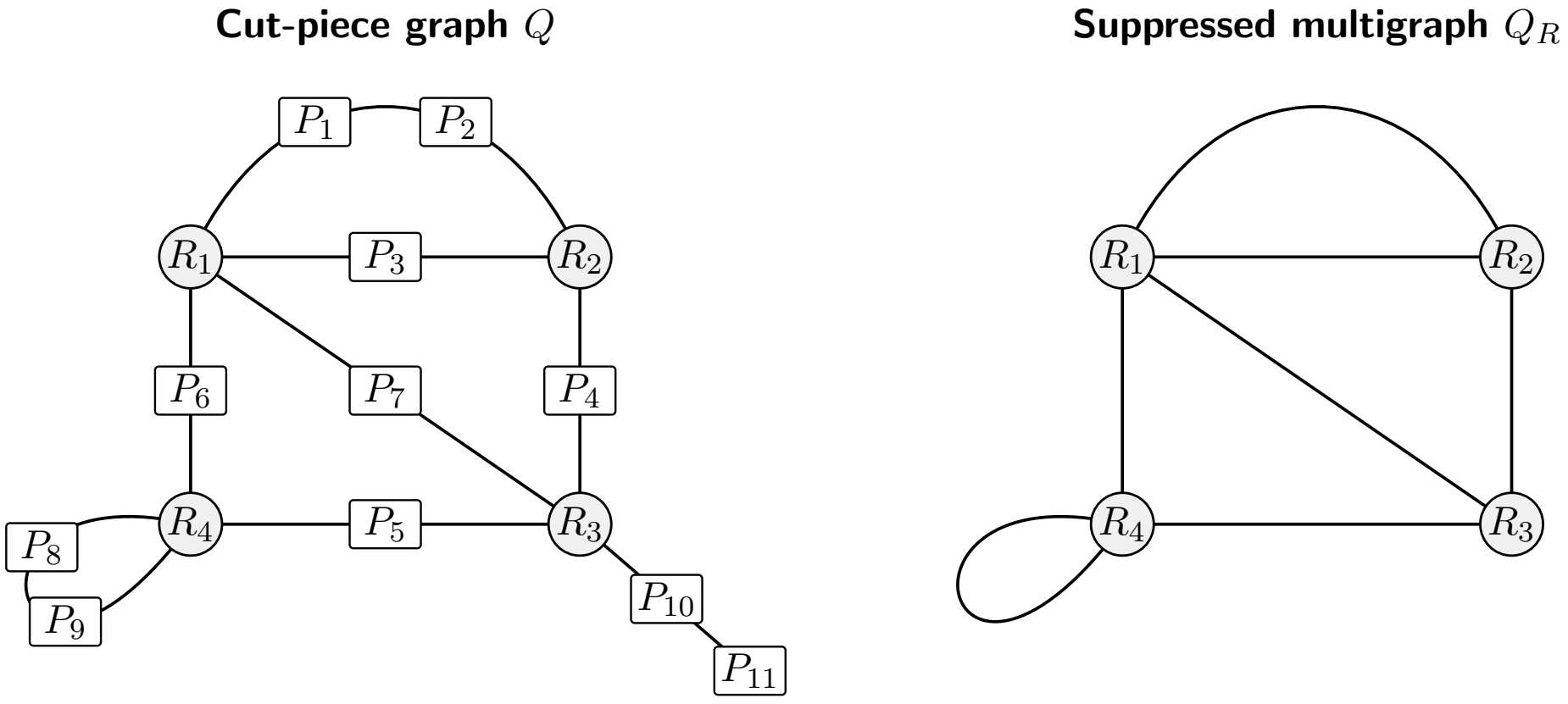

Given a graph $G$ and a cut-piece partition $(P_1,\dots,P_m,R_1,\dots,R_k)$, we define the \emph{cut-piece graph} $Q$ to be the multigraph obtained by contracting each part to a single vertex and retaining exactly the edges of $G$ that join distinct parts. We denote each vertex of $Q$ by its corresponding part. In particular, $\deg_Q(P_i)=|\partial(P_i)|\in\{1,2\}$ for each $i\in[m]$. When $k\ge 1$, we obtain a multigraph $Q_R$ on $\{R_1,\dots,R_k\}$ by first suppressing each degree-two $P_i$-vertex and then deleting each degree-one $P_i$-vertex together with its incident edge. We retain parallel edges and any loops created by suppression. In particular, a path through cut-pieces that leaves and returns to the same $R_j$ gives a loop at $R_j$ in $Q_R$. See \cref{fig:cut-piece-example} for an illustration of $Q$ and $Q_R$.

We call an integer $s$ \emph{light} if $|s|\in\{2,4\}$ and \emph{heavy} if $|s|=6$. These will be the flow values we are particularly interested in.

Let $H$ be a signed graph with a fixed bidirection, let $X\subseteq V(H)$, and let $k\ge 2$ be an integer. A \emph{nowhere-zero $k$-flow on $(H,X)$} is a function $\varphi\colon E(H)\to\{\pm1,\ldots,\pm(k-1)\}$ such that every vertex in $X$ has net flow zero. We note that a nowhere-zero $k$-flow on $H$ is simply when $X = V(H)$. 

A cycle in $H$ is \emph{unbalanced} if it contains an odd number of negative edges, and $H$ is \emph{balanced} if it contains no unbalanced cycle. Switching at a vertex reverses every edge end at that vertex, negating the net flow there and preserving flow conservation. It is well known that $H$ is balanced if and only if it can be switched so that every edge is positive.

The following proposition follows directly from Bouchet's characterization of flow-admissible signed graphs~\cite{Bouchet1983}.

\begin{proposition}[see {\cite[Proposition~2.2]{D}}]\label{prop:flow-admissible}
Let \(G\) be a connected signed graph. If, for every \(e\in E(G)\),
each component of \(G-e\) contains an unbalanced cycle, then \(G\)
is flow-admissible.
\end{proposition}

Let $P_1$ and $P_2$ be disjoint vertex sets in $G$ (these may be thought of as sets from a cut-piece partition), and for $i\in\{1,2\}$ let $\varphi_i$ be a nowhere-zero $k$-flow on $(P_i^+,P_i)$ with the bidirection inherited from $G$. If $\varphi_1(e)=\varphi_2(e)$ for every edge $e$ joining $P_1$ and $P_2$, then we can \emph{glue} the two flows to obtain a nowhere-zero $k$-flow $\varphi$ on $((P_1\cup P_2)^+,P_1\cup P_2)$. Indeed, we set $\varphi(e)=\varphi_i(e)$ for each $e\in E(P_i^+)$. The two functions agree on every common edge, and every vertex in $P_i$ still has net flow zero because each of its incident edges retains its value under $\varphi_i$. On an edge joining $P_1$ and $P_2$, the common flow value gives equal contributions at its endpoints if the edge is negative and opposite contributions if it is positive.

We now state our two key lemmas whose proofs are given in \cref{sec:lemma2} and \cref{sec:lemma1} respectively and illustrations of their statements are depicted in \cref{fig:remianing-extension} and \cref{fig:extension}.

\begin{lemma}[Remaining-component lemma]\label{lem:remaining-extension}
Let $G$ be a signed graph with a fixed bidirection, and let $R\subseteq V(G)$ be a nonempty set such that $G[R]$ is connected. Suppose that $|\partial(Y)|\geq 3$ for every nonempty proper subset $Y\subsetneq R$ such that $G[Y]$ is connected.

Let $D,H,L$ partition $\partial(R)$, where $|D|\leq 1$ and $|D\cup L|\geq 2$. If $D\neq\varnothing$, write $D=\{e_0\}$ and fix a light integer $\ell_0$ for $e_0$. Suppose that each edge in $H$ can be paired with a distinct edge in $L$ so that the endpoints in $R$ of each pair are joined by a path in $G[R]$ and these paths are pairwise edge-disjoint. A path may have length zero if the two edges have the same endpoint in $R$.

Then there exists a nowhere-zero integer $8$-flow $\varphi$ on $(R^+,R)$ such that $\varphi(e_0)=\ell_0$ if $D\neq\varnothing$, $\varphi(e)$ is heavy for every $e\in H$, and $\varphi(e)$ is light for every $e\in L$.
\end{lemma}

\begin{figure}[h!]
    \centering
    \begin{tikzpicture}[
    x=1cm, y=1cm, line cap=round, line join=round,
    heavy/.style={draw=black!92, line width=1.6pt},
    light/.style={draw=black!62, line width=.65pt},
    inside path/.style={draw=black!70, line width=.85pt},
    group brace/.style={decorate, decoration={brace,amplitude=3pt}, draw=black!52, line width=.45pt},
    description/.style={font=\sffamily\footnotesize, text=black, inner sep=0pt}
]
    \filldraw[fill=black!3, draw=black!42, line width=.65pt] (0,0) circle[radius=2.05];
    \node[font=\Large] at (0,2.5) {$R$};
    \coordinate (d)  at (-1.74, 0.00);
    \coordinate (h1) at ( 1.02, 1.48);
    \coordinate (h2) at ( 1.50, 0.90);
    \coordinate (l1) at ( 1.73,-0.40);
    \coordinate (l2) at ( 1.43,-0.98);
    \coordinate (l3) at ( 1.02,-1.56);

\draw[inside path] (h1)
    .. controls (.44,1.68) and (.39,1.05) .. (-.13,1.13)
    .. controls (-.64,1.22) and (-.68,.79) .. (-.39,.40)
    .. controls (-.15,.05) and (-.66,.00) .. (-.38,-.40)
    .. controls (-.12,-.80) and (.12,-.49) .. (.51,-.68)
    .. controls (.84,-.85) and (1.14,-1.05) .. (l2);
    \draw[inside path] (h2)
        .. controls (1.06,1.01) and (1.13,.57) .. (.77,.54)
        .. controls (.33,.52) and (.36,.10) .. (.68,-.02)
        .. controls (1.00,-.15) and (.97,-.50) .. (1.30,-.43)
        .. controls (1.46,-.39) and (1.58,-.35) .. (l1);

    \draw[light] (-4.08,0) -- (d);
    \node[anchor=east] at (-4.15,0) {$D$};
    \node[description, above=4pt] at (-3.10,0) {Fixed light};

    \foreach \v in {h1,h2} {
        \draw[heavy] (\v) -- (3.76,0 |- \v);
        \node[description, above=2.5pt] at (2.87,0 |- \v) {Heavy};
    }
    \foreach \v in {l1,l2,l3} {
        \draw[light] (\v) -- (3.76,0 |- \v);
        \node[description, above=2.5pt] at (2.87,0 |- \v) {Light};
    }
    \draw[group brace] (3.89,1.51) -- (3.89,.87) node[midway,right=6pt] {$H$};
    \draw[group brace] (3.89,-.37) -- (3.89,-1.59) node[midway,right=6pt] {$L$};

    \foreach \v in {d,h1,h2,l1,l2,l3} \fill (\v) circle[radius=1.6pt];
\end{tikzpicture}
    \caption{Illustration of \cref{lem:remaining-extension}}
    \label{fig:remianing-extension}
\end{figure}

\begin{lemma}[Cut-piece extension lemma]\label{lem:piece-extension}
Let $G$ be a connected cubic signed graph with a fixed bidirection, and let $P$ be a cut-piece of $G$ such that $G[P]$ contains an unbalanced cycle.
\begin{enumerate}
    \item If $\partial(P)=\{e\}$, then for every light integer $s$, there exists a nowhere-zero $8$-flow $\varphi$ on $(P^+,P)$ such that $\varphi(e)=s$.
    \item If $\partial(P)=\{e,f\}$, then for every heavy integer $s$ and every light integer $t$, there exists a nowhere-zero $8$-flow $\varphi$ on $(P^+,P)$ such that $\varphi(e)=s$ and $\varphi(f)=t$.
    \item If $\partial(P)=\{e,f\}$, then for every light integer $s$, there exists a nowhere-zero $8$-flow $\varphi$ on $(P^+,P)$ such that $\varphi(e)=s$ and $\varphi(f)$ is light.
\end{enumerate}
\end{lemma}

\begin{figure}[h!]
    \centering
    
\begingroup

\tikzset{
    piece/.style={circle, draw=black!45, fill=black!3, line width=.55pt,
                  minimum size=1.32cm, inner sep=0pt, font=\large},
    light/.style={draw=black!62, line width=.65pt},
    heavy/.style={draw=black!92, line width=1.6pt},
    edge text/.style={font=\sffamily\footnotesize, inner sep=0pt, above=4pt},
    value/.style={circle, draw=blue!55!black, text=blue!55!black,
                  minimum size=11pt, inner sep=.4pt, line width=.48pt,
                  font=\small},
    edge name/.style={font=\small, inner sep=0pt}
}

\newcommand{\leftedge}[2]{%
    \draw[#1] (-2.00,0) -- (-.52,0);
    \fill (-.52,0) circle[radius=1.4pt];
    \node[edge name,anchor=east,xshift=-2pt] at (-2.00,0) {$e$};
    \node[edge text] at (-1.46,0) {#2};
}
\newcommand{\rightedge}[1]{%
    \draw[light] (.52,0) -- (2.00,0);
    \fill (.52,0) circle[radius=1.4pt];
    \node[edge name,anchor=west,xshift=2pt] at (2.00,0) {$f$};
    \node[edge text] at (1.46,0) {#1};
}
\newcommand{\cutpanel}[1]{%
    \begin{tikzpicture}[baseline=0pt, line cap=round]
        \node[piece] at (0,0) {$P$};
        #1
    \end{tikzpicture}%
}

\newcommand{\panelgap}{.40cm}
\newcommand{\panelbar}{\textcolor{black!16}{\rule[-.68cm]{.35pt}{1.38cm}}}

\setlength{\tabcolsep}{0pt}
\begin{tabular}{@{\hspace{\panelgap}}c@{\hspace{\panelgap}}c@{\hspace{\panelgap}}c@{\hspace{\panelgap}}c@{\hspace{\panelgap}}c@{\hspace{\panelgap}}}
    (1) & & (2) & & (3) \\[4pt]
    \cutpanel{
        \leftedge{light}{Fixed light}
        \node[value] at (-1.46,-.29) {$s$};
    } & \panelbar &
    \cutpanel{
        \leftedge{heavy}{Fixed heavy}
        \rightedge{Fixed light}
        \node[value] at (-1.46,-.29) {$s$};
        \node[value] at (1.46,-.29) {$t$};
    } & \panelbar &
    \cutpanel{
        \leftedge{light}{Fixed light}
        \rightedge{Light}
        \node[value] at (-1.46,-.29) {$s$};
    }
\end{tabular}

\endgroup

    \caption{Illustration of \cref{lem:piece-extension}}
    \label{fig:extension}
\end{figure}


One of the tools used in the proofs of \cref{lem:remaining-extension} and \cref{lem:piece-extension} is the celebrate Tutte's factor theorem. Let \(K\) be a multigraph and let \(d:V(K)\to \mathbb{Z}\). A \emph{\(d\)-factor}
of \(K\) is a spanning subgraph \(F\) of \(K\) such that
\(\deg_F(v)=d(v)\) for every \(v\in V(K)\).

\begin{theorem}[Tutte's factor theorem~\cite{T}]\label{thm:tutte}
Let \(K\) be a multigraph and let \(d(v)\) be a prescribed
nonnegative integer at each vertex \(v\). Then \(K\) has a
\(d\)-factor if and only if, for every pair of disjoint sets
\(S,T\subseteq V(K)\),
\[
    d(S)-d(T)+\sum_{v\in T}\deg_{K-S}(v)\geq q(S,T).
\]
Here \(d(X)=\sum_{v\in X}d(v)\), and \(q(S,T)\) is the number
of components \(C\) of \(K-(S\cup T)\) for which
\(d(V(C))+e_K(C,T)\) is odd, where \(e_K(C,T)\) counts the edges
of \(K\) joining \(C\) to \(T\), with multiplicity.
\end{theorem}

\section{Outline of the proofs in the paper}\label{sec:outline}

Using the terminology from \cref{sec:prelim}, we first outline the proof of \cref{main} and then the proofs of \cref{lem:remaining-extension} and \cref{lem:piece-extension}.

\noindent\textbf{Outline of the proof of \cref{main}.} Suppose that \cref{main} is false. By a common reduction to cubic graphs, we may choose a connected cubic counterexample $G$ with as few vertices as possible. By the $3$-edge-connected case, $G$ has an edge cut of size one or two. We use these cuts to partition $G$. Our goal is to construct nowhere-zero integer $8$-flows on the parts that agree on their common boundary edges.

Choose a cut-piece partition $(P_1,\dots,P_m,R_1,\dots,R_k)$ of $G$, and let $Q$ be its cut-piece graph (see \cref{fig:cut-piece-example}). Since $G$ has an edge cut of size one or two, we have $m\geq 1$. We show that each $G[P_i]$ contains an unbalanced cycle, so \cref{lem:piece-extension} applies to every $P_i$. If $k=0$, then $Q$ is a path or a cycle. On a path, we use Lemma~\ref{lem:piece-extension}(1) at the two ends and Lemma~\ref{lem:piece-extension}(3) to extend a light value from one cut-piece to the next. On a cycle, we prescribe a heavy value on one edge. Lemma~\ref{lem:piece-extension}(2) lets us start with a light value on the next edge, Lemma~\ref{lem:piece-extension}(3) lets us continue around the cycle, and Lemma~\ref{lem:piece-extension}(2) lets us meet the prescribed heavy value when we return. In either case we obtain the desired flow, so we may assume that $k\geq 1$.

We wish to choose a flow on each $R_i$ using \cref{lem:remaining-extension}. The difficulty is that an edge $R_iR_j$ of $Q_R$ represents a whole path of cut-pieces in $Q$. If the flows on $R_i$ and $R_j$ both give light values at their ends of the path, those values may be incompatible. Indeed, starting with a light value at $R_i$, Lemma~\ref{lem:piece-extension}(3) lets us extend along the path and obtain \emph{some} light value at $R_j$. This works if we choose the flow on $R_j$ afterwards. On a forest, we can do exactly this by working from each root toward its leaves. The difficulty arises when we come around a cycle to an $R_j$ whose flow has already been chosen.

This is where heavy values are useful. If one end of a path is light and the other is heavy, then \emph{any} two such values are compatible. We start from the light end, use Lemma~\ref{lem:piece-extension}(3) along the path, and use Lemma~\ref{lem:piece-extension}(2) at the last cut-piece to meet the heavy value. Thus we would like to choose a set $A$ of edges of $Q_R$ so that $Q_R-A$ is a forest and each path represented by an edge of $A$ has one heavy end and one light end. There is one further requirement. To apply \cref{lem:remaining-extension} at $R_i$, each heavy boundary edge needs a distinct light partner, and the paths joining the pairs in $G[R_i]$ must be edge-disjoint.

We choose $A$ so that $Q_R[A]$ has even degree at every vertex and $F=Q_R-A$ is a forest. The even degrees let us pair the boundary edges coming from $A$ at each $R_i$. By choosing a pairing of minimum total path length in a spanning tree of $G[R_i]$, we obtain the required edge-disjoint paths. Now each boundary edge coming from $A$ belongs to two pairs: one at its $R_i$ and one consisting of the two ends of its path of cut-pieces. Following these two kinds of pairs alternately around even cycles lets us assign heavy and light edges that achieve both things we need: each heavy edge has a light partner at its $R_i$, and each path represented by $A$ has one heavy end and one light end.

It remains to choose the flows. The maximality of the cut-piece partition gives the cut condition in \cref{lem:remaining-extension} at each $R_i$. Root each tree of $F$ and choose a flow at its root. Once the flow at a parent is chosen, we use Lemma~\ref{lem:piece-extension}(3) along the path to each child and prescribe the resulting light value at the child. Since each child has only one parent, this is the only boundary value we need to prescribe when applying \cref{lem:remaining-extension} there. We can now extend over every path represented by $A$, since its light and heavy values are compatible. For a path with only one boundary edge, we extend its light value along the path by Lemma~\ref{lem:piece-extension}(3) and finish at the last cut-piece by Lemma~\ref{lem:piece-extension}(1). Gluing the flows gives a nowhere-zero integer $8$-flow on $G$, a contradiction.

\noindent\textbf{Outline of the lifting arguments in \cref{lem:remaining-extension} and \cref{lem:piece-extension}.}

The goal of \cref{lem:remaining-extension} is to construct a nowhere-zero integer $8$-flow on $(R^+,R)$ that gives each edge in $H$ a heavy value, each edge in $L$ a light value, and the edge in $D$, if present, its prescribed value. The reason for this distinction is simple. If we add or subtract a multiple of $6$ from a light value, it stays light as long as the result is in $\{\pm1,\dots,\pm7\}$. The same is true for a heavy value. This lets us choose the residues on the boundary edges first and then adjust the integer values to get conservation at each vertex of $R$, keeping the prescribed value on $e_0$ fixed if $D\neq\varnothing$.

To obtain the residues, we form an auxiliary graph $R'$ from $G[R]$. We omit the edges in $H$, since their eventual values contribute zero modulo $6$. For each edge in $D\cup L$, we give it a new endpoint outside $R$ and add a negative loop at that endpoint. We show that $R'$ is flow-admissible, so \cref{thm:DeVosetal} gives a nowhere-zero $\mathbb{Z}_6$-flow on $R'$. At each new endpoint, the two ends of the loop contribute equally, so the boundary edge has an even, nonzero residue, either $2$ or $4$. If $D=\{e_0\}$, negating the flow if necessary gives $e_0$ the residue of its prescribed value, which we now fix.

We want to add $6$ to an edge value and keep track of what happens at its ends. On a positive edge, this adds $6$ at one end and subtracts $6$ at the other. To make the count simpler, we form $R''$ by subdividing each positive edge of $G[R]$ and giving the two resulting edges opposite residues. We direct both ends of every edge whose value we may change outward, adjusting signs to preserve the contributions modulo $6$ in $R$. Now adding $6$ adds $6$ at each end. We remove the exterior loops and identify the exterior endpoints of the edges in $L$ at $z$. For each omitted heavy edge, we put a negative loop of residue $3$ at its endpoint in $R$. The loop can take value $-3$ or $3$, and its two ends together give the $-6$ or $6$ we need. We do all of this so that the boundary edges will have the right values when we put them back, and the only question left is where to add $6$ to bring the net flow to zero at each vertex of $R$ and each subdivision vertex.

Finally, we start each edge of $R''$ at its smallest allowed integer value, keeping the prescribed value on $e_0$ if present. The net flow at each vertex of $R$ and at each subdivision vertex is then a multiple of $6$. For example, if the net flow at $v$ is $-12$, we need exactly two increases of $6$ at $v$. This is why we construct the multigraph $K$. Each copy of an edge represents one allowed increase of $6$, and the required degree at $v$ is the number of such increases needed there. We verify the conditions of Tutte's factor theorem (\cref{thm:tutte}) to obtain a $d$-factor of $K$. Making the increases selected by this factor gives integer conservation at every required vertex. Restoring the original edges then gives the desired flow on $(R^+,R)$.

We now turn to \cref{lem:piece-extension}. Part~(1) follows directly. A cut-piece with one boundary edge consists of a single vertex with a negative loop, so the two ends of the loop can balance any prescribed light value on the boundary edge. Part~(3) uses the construction from \cref{lem:remaining-extension} with one boundary value prescribed and the other allowed to be any light value.

It remains to explain part~(2). Recall that in the construction of $R''$, we identified the exterior endpoints of the edges in $L$ at a vertex $z$. Since we do not require flow conservation at $z$, we have the freedom to choose $d(z)$ so that the sum of the required degrees is even, a necessary condition for the existence of a $d$-factor. In Lemma~\ref{lem:piece-extension}(2), however, both boundary values are prescribed, so we have no such vertex $z$. We follow the same lifting argument as before, with one additional step. If the sum of the required degrees is odd, we find an unbalanced cycle in $G[P]$ along which we can add $3$ modulo $6$ while preserving our nowhere-zero $\mathbb{Z}_6$-flow and both prescribed boundary values. Since this cycle contains an odd number of negative edges, we show that this adjustment changes the parity of the sum of the required degrees. We can then proceed as before and apply Tutte's factor theorem to obtain the desired flow.

\begin{figure}[htbp]
    \centering
    \begin{tikzpicture}[
        heading/.style={
            font=\small\bfseries,
            align=center,
            text width=.42\linewidth,
            inner sep=0pt
        },
        reading box/.style={
            draw=black!45,
            rounded corners=2pt,
            line width=.45pt,
            text width=.41\linewidth,
            align=center,
            inner xsep=4pt,
            inner ysep=5pt,
            font=\small
        },
        next/.style={
            -{Stealth[length=4pt,width=3.5pt]},
            draw=black!65,
            line width=.6pt
        }
    ]

    \node[heading] (main-heading) at (0,0)
        {To follow the main proof};

    \node[reading box,below=4mm of main-heading] (definitions)
        {Read the definitions in \cref{sec:prelim}.};

    \node[reading box,below=5mm of definitions] (statements)
        {Read the statements of the two lifting lemmas.
         Note which edge values each lemma lets us choose.};

    \node[reading box,below=5mm of statements] (main-proof)
        {Read the proof of \cref{main} in \cref{sec:mainproof}
         to see how the flows fit together.};

    \draw[next] (definitions) -- (statements);
    \draw[next] (statements) -- (main-proof);

    \node[heading] (lifting-heading) at (.50\linewidth,0)
        {To follow the lifting lemmas};

    \node[reading box,below=4mm of lifting-heading] (appendix)
        {Start with the $3$-edge-connected case in
         Appendix~\ref{appendix-3ec} (Optional, it would be a good warm-up).};

\node[reading box,below=5mm of appendix] (remaining)
    {Read the proof of \cref{lem:remaining-extension}, skipping
     the proof of the final claim, which verifies Tutte's condition.};

\node[reading box,below=5mm of remaining] (piece)
    {Read the proof of \cref{lem:piece-extension}. In part~(2),
     skip the proof of the final claim verifying Tutte's condition.};

\node[reading box,below=5mm of piece] (claims)
    {Return to both claims and read how Tutte's condition
     is verified in each case.};

    \draw[next] (appendix) -- (remaining);
    \draw[next] (remaining) -- (piece);
    \draw[next] (piece) -- (claims);

    \end{tikzpicture}
    \caption{Suggested reading paths for the proof of \cref{main}
    and the proofs of the lifting lemmas.}
    \label{fig:reading-paths}
\end{figure}
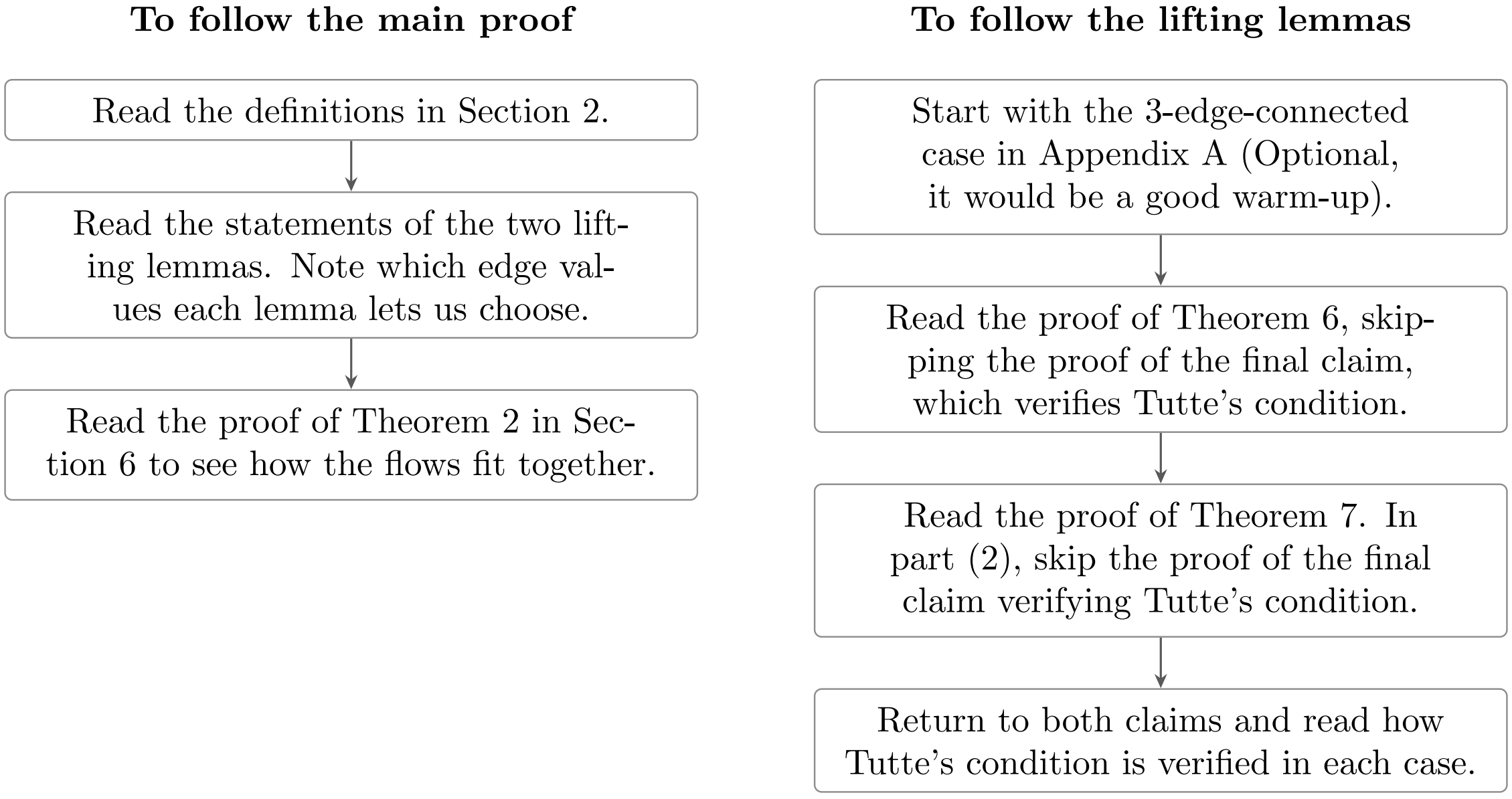

Readers who wish to see how the lifting lemmas are used can read
their statements and then proceed directly to the proof of
\cref{main}. To study the proofs of the lemmas, we suggest starting
with Appendix~\ref{appendix-3ec}, where the lifting construction
appears in the simpler setting of a $3$-edge-connected graph.
The two reading paths are shown in \cref{fig:reading-paths}.

\section{Proof of \cref{lem:remaining-extension}}\label{sec:lemma2}

\begin{proof}[Proof of \cref{lem:remaining-extension}]
Let $G,R,D,H,L$ be as in the statement. If $D\neq\varnothing$, write $D=\{e_0\}$ and let $\ell_0$ denote the fixed light value on $e_0$. Since $|D\cup L|\geq 2$ and $|D|\leq 1$, we have $L\neq\varnothing$.

Starting from $G[R]$, construct $R'$ as follows. For each edge $e\in D\cup L$, keep its endpoint in $R$ and give it a new endpoint $z_e$ outside $R$, distinct for each $e$. Give $e$ its original sign and bidirection and add a negative loop at $z_e$. The edges in $H$ are omitted. To apply Theorem~\ref{thm:DeVosetal} to $R'$ and obtain a $\mathbb{Z}_6$-flow, we first show that $R'$ is flow-admissible.

\begin{claim}\label{claim:R-prime-flow-admissible}
$R'$ is flow-admissible.
\end{claim}

\begin{proofc}
It suffices to show that for every $e\in E(R')$, each component of $R'-e$ contains an unbalanced cycle by \cref{prop:flow-admissible}.  Let $e$ be a edge of $G[R]$. If $e$ is not a bridge, then $R'-e$ is connected and contains all the added negative loops. As $L\neq \varnothing$, at least one loop exists.

Now suppose that $e$ is a bridge of $G[R]$, and let $Y$ be the vertex set of a component of $G[R]-e$. We wish to show that some edge in $D\cup L$ has an endpoint in $Y$. Since $Y$ is a nonempty proper subset of $R$ and $G[Y]$ is connected, we have $|\partial(Y)|\geq 3$. Since only $e$ joins $Y$ to $R\setminus Y$, at least two edges of $\partial(R)$ have an endpoint in $Y$. Choose two such edges. If either belongs to $D\cup L$, we are done. Otherwise, both belong to $H$. Their $(H,L)$-paths are edge-disjoint, so at least one of the two paths avoids $e$. This path starts in $Y$ and therefore stays in $Y$, so its other end is an endpoint of an edge in $L$.

It remains to consider the edges added in the construction of $R'$. If $e$ is the negative loop at some $z_f$, then $R'-e$ is connected and contains another negative loop since $|D\cup L|\ge 2$. If $e$ joins $z_f$ to $R$, then one component of $R'-e$ consists of $z_f$ and its negative loop, and the other contains the negative loop at $z_{f'}$ for any $f'\in(D\cup L)\setminus\{f\}$. Thus in every case each component of $R'-e$ contains an unbalanced cycle, as desired.
\end{proofc}

By \cref{thm:DeVosetal}, $R'$ admits a balanced nowhere-zero $\mathbb{Z}_2\times\mathbb{Z}_3$-flow $\psi$, which we view as a $\mathbb{Z}_6$-flow via the isomorphism $r\mapsto(r\bmod 2,r\bmod 3)$ from $\mathbb{Z}_6$ to $\mathbb{Z}_2\times\mathbb{Z}_3$. 

We now use the negative loops in $R'$ to control the values of $\psi$ on the boundary edges. Consider any $f\in D\cup L$, and let $\lambda_f$ denote the negative loop at $z_f$. The only edges incident with $z_f$ are $f$ and $\lambda_f$. Since the two ends of $\lambda_f$ have the same incidence sign, flow conservation at $z_f$ gives $\psi(f)=\pm 2\psi(\lambda_f)$ in $\mathbb{Z}_6$. Thus $\psi(f)$ is even and nonzero, so $\psi(f)\in\{2,4\}$.

Now suppose $D=\{e_0\}$. Since $\ell_0\in\{\pm2,\pm4\}$, its residue modulo $6$ is also either $2$ or $4$. If $\psi(e_0)\not\equiv\ell_0\pmod{6}$, replace $\psi$ by $-\psi$ on every edge of $R'$. This preserves flow conservation and interchanges $2$ and $4$ modulo $6$.

We now construct a second auxiliary graph \(R''\) from \(R'\) and assign a value \(\psi''(e)\in\mathbb Z_6\) to each edge \(e\) of \(R''\). For each edge, except \(e_0\) if present, we will choose an integer value in \(\{\pm1,\ldots,\pm7\}\) congruent to \(\psi''(e)\) modulo \(6\). The construction will ensures that these choices give heavy values on the edges of \(H\) and light values on the edges of \(L\) when we restore the original edges. 

Starting from $R'$, construct $R''$ and define $\psi''$ on its edges as follows. All values of $\psi''$ are taken in $\mathbb{Z}_6$ (see \cref{fig:remain-mid-construction}). 
\begin{enumerate}
    \item For each $f\in D\cup L$, delete the negative loop at $z_f$ and keep the edge $f=vz_f$, where $v\in R$. If $D=\{e_0\}$, keep $z_{e_0}$ separate, retain the sign and bidirection of $e_0$, and set $\psi''(e_0)=\psi(e_0)$.

    \item For each $h\in H$, let $v$ be its endpoint in $R$. Add a negative loop $\lambda_h$ at $v$, direct both ends away from $v$, and set $\psi''(\lambda_h)=3$.

    \item Identify all vertices $z_f$ with $f\in L$ into a single vertex $z$. For each $f=vz_f$ with $f\in L$, keep the name $f$ for the resulting edge $vz$. Give $f$ a negative sign and direct both ends outward. To preserve its contribution at $v$, set
    \[
        \psi''(f)=\begin{cases}\psi(f), & \text{if $f$ was directed away from $v$ in $R'$,}\\-\psi(f), & \text{if $f$ was directed toward $v$ in $R'$.}\end{cases}
    \]

    \item Subdivide each positive edge $e$ of $G[R]$, directed from $x$ to $y$, with a new vertex $w_e$. Give both resulting edges a negative sign and direct both ends of each edge outward. Set $\psi''(xw_e)=\psi(e)$ and $\psi''(w_ey)=-\psi(e)$.

    \item For each negative edge $e$ of $G[R]$, direct both ends outward and set
    \[
        \psi''(e)=\begin{cases}\psi(e), & \text{if both ends of $e$ were directed outward in $R'$,}\\-\psi(e), & \text{if both ends of $e$ were directed inward in $R'$.}\end{cases}
    \]
\end{enumerate}

\begin{figure}[h!]
    \centering
    \begin{tikzpicture}[
    line cap=round,
    line join=round,
    internal/.style={
        draw=black!45,
        line width=.4pt
    },
    unchanged/.style={
        draw=black!65,
        line width=.5pt
    },
    negative/.style={
        draw=red!70!black,
        line width=.7pt,
        postaction={decorate},
        decoration={markings,
            mark=at position .23 with
                {\arrow{Stealth[length=3.2pt,width=2.6pt]}},
            mark=at position .77 with
                {\arrowreversed{Stealth[length=3.2pt,width=2.6pt]}}
        }
    },
    negative loop/.style={
        draw=red!70!black,
        line width=.7pt,
        postaction={decorate},
        decoration={markings,
            mark=at position .34 with
                {\arrow{Stealth[length=3.2pt,width=2.6pt]}},
            mark=at position .66 with
                {\arrowreversed{Stealth[length=3.2pt,width=2.6pt]}}
        }
    },
    short negative/.style={
        draw=red!70!black,
        line width=.7pt,
        postaction={decorate},
        decoration={markings,
            mark=at position .42 with
                {\arrow{Stealth[length=2.8pt,width=2.6pt]}},
            mark=at position .58 with
                {\arrowreversed{Stealth[length=2.8pt,width=2.6pt]}}
        }
    },
    positive/.style={
        draw=black!65,
        line width=.6pt,
        postaction={decorate},
        decoration={markings,
            mark=at position .5 with
                {\arrow{Stealth[length=3.2pt,width=2.6pt]}}
        }
    },
    value/.style={
        circle,
        draw=blue!65!black,
        text=blue!65!black,
        fill=white,
        line width=.3pt,
        font=\fontsize{5}{6}\selectfont,
        minimum size=8pt,
        text width=7pt,
        text height=3.5pt,
        text depth=.8pt,
        align=center,
        inner sep=0pt,
        outer sep=0pt
    },
    fixed value/.style={
        value
    },
    lab/.style={
        font=\fontsize{6}{7}\selectfont,
        inner sep=.5pt
    },
    panel title/.style={
        font=\fontsize{7}{8.4}\selectfont,
        align=center,
        text width=3.8cm,
        anchor=north,
        inner sep=2pt,
        outer sep=0pt
    }
]

\newcommand{\panel}[4]{%
\begin{scope}[shift={(#2,#3)}]
\begin{scope}[scale=1.55]

    \filldraw[
        fill=black!3,
        draw=black!35,
        line width=.4pt
    ] (0,0) circle[radius=.58];

    \node[lab] at (-.36,.25) {$R$};

    \coordinate (d)  at (-.58,0);
    \coordinate (zd) at (-1.22,0);

    \coordinate (h1) at (-.13,.55);
    \coordinate (h2) at (.33,.46);

    \coordinate (v1) at (.55,.18);
    \coordinate (v2) at (.58,0);
    \coordinate (v3) at (.43,-.38);

    \coordinate (z1) at (1.32,.37);
    \coordinate (z2) at (1.32,0);
    \coordinate (z3) at (1.32,-.51);
    \coordinate (z)  at (1.68,0);

    \coordinate (x) at (-.43,-.30);
    \coordinate (w) at (-.115,-.30);
    \coordinate (y) at (.20,-.30);

    \draw[internal] (h1)
        .. controls (-.15,.31) and (-.03,.17) .. (.20,.13)
        .. controls (.35,.10) and (.47,.04) .. (v2);

    \draw[internal] (h2)
        .. controls (.29,.33) and (.41,.23) .. (v1);

    \draw[unchanged] (zd) -- (d);
    \node[lab,above=2pt] at (-.90,0) {$e_0$};
    \node[fixed value] at (-.90,-.20) {$\ell_0$};

    \ifnum#1<3
        \draw[unchanged] (v1) -- (z1);
        \draw[unchanged] (v2) -- (z2);
        \draw[unchanged] (v3) -- (z3);

        \node[lab,above=2pt] at (.96,.28) {$f_1$};
        \node[lab,above=2pt] at (.96,0) {$f_2$};
        \node[lab,below=2pt] at (.94,-.45) {$f_3$};
    \else
        \draw[negative] (v1)
            .. controls (1.02,.48) and (1.62,.36) .. (z);

        \draw[negative] (v2) -- (z);

        \draw[negative] (v3)
            .. controls (1.00,-.72) and (1.62,-.49) .. (z);

        \node[value] at (1.18,.51) {$r_1$};
        \node[value] at (1.18,-.18) {$r_2$};
        \node[value] at (1.18,-.70) {$r_3$};

        \node[lab,right=3pt] at (z) {$z$};
    \fi

    \ifnum#1=0
        \draw[negative loop] (zd)
            .. controls (-1.52,.19)
            and (-1.52,-.19) .. (zd);

        \foreach \i in {1,2,3}{
            \draw[negative loop] (z\i)
                .. controls +(.28,.17)
                and +(.28,-.17) .. (z\i);
        }
    \fi

    \ifnum#1>1
        \draw[negative loop] (h1)
            .. controls (-.43,1.00)
            and (.17,1.00) .. (h1);

        \draw[negative loop] (h2)
            .. controls (.33,.89)
            and (.89,.89) .. (h2);

        \node[value] at (-.13,1.06) {$3$};
        \node[value] at (.60,.98) {$3$};

        \node[lab,anchor=east] at (-.2,.75)
            {$\lambda_{h_1}$};
        \node[lab,anchor=east] at (.4,.75)
            {$\lambda_{h_2}$};
    \fi

    \ifnum#1<4
        \draw[positive] (x) -- (y);
        \node[value] at (-.115,-.10) {$r$};
    \else
        \draw[short negative] (x) -- (w);
        \draw[short negative] (w) -- (y);

        \node[value] at (-.28,-.56) {$r$};
        \node[value] at (.05,-.56)
            {$\scriptscriptstyle -\!r$};

        \node[lab,above=3pt] at (w) {$w_{xy}$};
    \fi

    \node[lab,above=3pt] at (x) {$x$};
    \node[lab,above=3pt] at (y) {$y$};

    \foreach \p in {d,zd,h1,h2,v1,v2,v3,x,y}{
        \fill[black] (\p) circle[radius=1.2pt];
    }

    \ifnum#1<3
        \foreach \i in {1,2,3}{
            \fill[black] (z\i) circle[radius=1.2pt];
        }
    \else
        \fill[black] (z) circle[radius=1.2pt];
    \fi

    \ifnum#1=4
        \fill[black] (w) circle[radius=1.2pt];
    \fi

\end{scope}

    \node[panel title] at (.30,-1.65)
        {\textbf{#1.} #4};

\end{scope}
}

\panel{1}{0}{0}
    {Start with \(R'\)}

\panel{2}{4.60}{0}
    {Delete exterior loops}

\panel{3}{9.20}{0}
    {Add loops for \(H\)}

\panel{4}{1.90}{-4.60}
    {Merge endpoints for \(L\)}

\panel{5}{7.30}{-4.60}
    {Subdivide to obtain \(R''\)}

\path (0,-7.00);

\end{tikzpicture}
    \caption{The construction $R''$. The loops representing the two edges in $H$ have residue $3$. For $f_i\in L$ with endpoint $v_i\in R$, the edge $v_i z$ has residue $r_i=\psi(f_i)$ if $f_i$ points away from $v_i$, and $r_i=-\psi(f_i)$ if $f_i$ points toward $v_i$. All circled flow values are taken modulo $6$.}
    \label{fig:remain-mid-construction}
\end{figure}
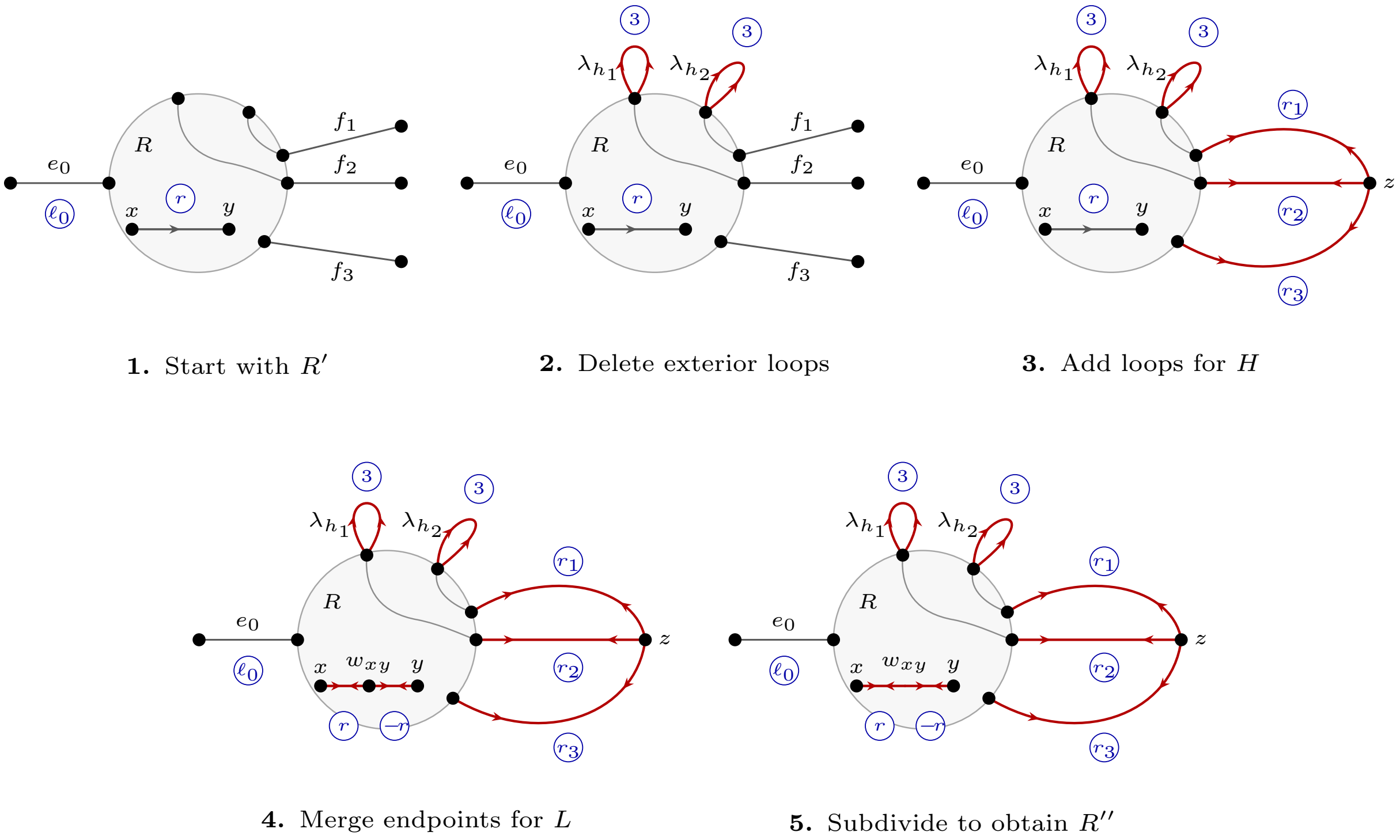

We note two important properties of $(R'',\psi'')$. First, $\psi''$ satisfies flow conservation modulo $6$ at every vertex of $R$ and at every subdivision vertex. Indeed, the deleted loops lie outside $R$, each new loop $\lambda_h$ contributes $3+3\equiv 0\pmod{6}$ at its vertex, and all other modifications preserve the contribution of each original edge at its endpoints in $R$. At the subdivision vertex $w_e$ of a positive edge $e$ directed from $x$ to $y$, the two contributions sum to $\psi''(xw_e)+\psi''(w_ey)=\psi(e)-\psi(e)=0$ in $\mathbb{Z}_6$.

Second, suppose we choose an integer $\varphi''(e)\in\{\pm1,\dots,\pm7\}$ congruent to $\psi''(e)$ modulo $6$ for each $e\in E(R'')$. These congruences give the desired magnitudes when we restore the boundary edges. Indeed, for each $h\in H$, we have $\psi''(\lambda_h)=3$, so $\varphi''(\lambda_h)\in\{-3,3\}$. Since both ends of $\lambda_h$ point outward, its contribution at its vertex is $2\varphi''(\lambda_h)\in\{-6,6\}$. Giving $h$ this same contribution at its endpoint in $R$ therefore gives $h$ a heavy value. For each $f\in L$, the corresponding edge $vz$ has modular value $2$ or $4$, so its integer value belongs to $\{-4,2\}$ or $\{-2,4\}$, respectively. Giving $f$ the same contribution at $v$, with its original bidirection, therefore gives $f$ a light value. If $D=\{e_0\}$, we prescribe $\varphi''(e_0)=\ell_0$, which is possible since $\psi''(e_0)\equiv\ell_0\pmod{6}$.

It remains to choose these integer values so that \textit{integer} flow conservation holds at every vertex of $R$ and at every subdivision vertex. We start each edge at its smallest allowed value, keeping $\ell_0$ fixed on $e_0$ if present. We then use Tutte's factor theorem to determine how many times to add $6$ to each starting value so that the resulting values $\varphi''(e)$ give net flow zero at each of these vertices.

To apply Tutte's factor theorem, let $K$ be the unsigned multigraph obtained from $R''$ by replacing each edge $e$ with $m(e)$ copies having the same endpoints, where
\[
m(e)=\begin{cases}0 & \text{if }e\in D,\\ 1 & \text{if }e\notin D\text{ and }\psi''(e)\in\{2,3,4\},\\ 2 & \text{if }e\notin D\text{ and }\psi''(e)\in\{1,5\}.\end{cases}
\]
In words, upon application of Tutte's factor theorem, each selected copy of $e$ will represent one increase of $6$ from its starting value. Thus, for $e\notin D$, $m(e)$ is one less than the number of integers in $\{\pm1,\ldots,\pm7\}$ congruent to $\psi''(e)$ modulo $6$. If $D=\{e_0\}$, then the only allowed value on $e_0$ is $\ell_0$, so $m(e_0)=0$. For example, if $\psi''(e)=1$, then the smallest allowed value is $-5$. Adding $6$ once gives $1$, and adding $6$ again gives $7$. We therefore put two copies of $e$ in $K$, so that selecting zero, one, or two copies in the factor gives $e$ the value $-5$, $1$, or $7$, respectively.

We are now ready to define the desired degrees for our spanning subgraph of $K$. If $D=\{e_0\}$, set $d(z_{e_0})=0$, since $m(e_0)=0$ and hence the endpoint $z_{e_0}$ of $e_0$ is isolated in $K$.

For each edge $e\notin D$ of $R''$, let $a(e)$ be the unique integer in $\{-7,\ldots,-2\}$ congruent to $\psi''(e)$ modulo $6$. If $D=\{e_0\}$, set $a(e_0)=\ell_0$. Thus, the allowed integer values on each edge $e$ are precisely $a(e)+6j$ for $j\in\{0,\ldots,m(e)\}$. For each $v\in R$ and each subdivision vertex $v=w_{xy}$, let $a(v)$ be the net flow at $v$ when each edge $e$ is given value $a(e)$, counting both ends of a loop. Define
\[d(v)=\min\{i\in\mathbb{Z}_{\geq 0}:a(v)+6i\geq 0\}.\]

We claim that $a(v)+6d(v)=0$ (or equivalently $d(v) = -a(v)/6$). For every edge $e\notin D$, we have $a(e)\leq -2$, and both ends of $e$ point outward. Thus each end of $e$ contributes $a(e)$ at its vertex. The only possible positive contribution to $a(v)$ comes from $e_0$, if present, and is at most $|\ell_0|\leq 4$. Hence $a(v)\leq 4$. Since $a(e)\equiv\psi''(e)\pmod{6}$ on every edge and $\psi''$ satisfies flow conservation at $v$ modulo $6$, $a(v)$ is a multiple of $6$. It follows that $a(v)$ is either zero or a negative multiple of $6$. Thus adding $6$ repeatedly to $a(v)$ reaches zero exactly, and $d(v)$ is the number of such increases needed.

It remains to define $d(z)$. By the handshaking lemma, $\sum_{v\in V(K)}d(v)$ must be even. We therefore choose $d(z)>\sum_{v\ne z}d(v)+|V(K)|+2$ with $d(z)\equiv\sum_{v\ne z}d(v)\pmod{2}$. We add $d(z)$ auxiliary loops at $z$ to $K$ so that the factor can reach degree $d(z)$ by supplementing the selected edges from $z$ to $R$ two at a time in degree.

\textbf{An explicit example.}
We follow the edge \(yw_{xy}\) through the five diagrams in
\cref{fig:example-lemma2}. Each numbered step corresponds to one
diagram, read from left to right.

\begin{figure}[h!]
    \centering
    \begin{tikzpicture}[
    line cap=round,
    line join=round,
    scale=1.12,
    transform shape
]

\definecolor{positive}{HTML}{19734A}
\definecolor{negative}{HTML}{AA3137}
\definecolor{valueblue}{HTML}{164C91}
\definecolor{degreeink}{HTML}{87551D}
\definecolor{degreefill}{HTML}{FFF3DB}

\tikzset{
    ordinary/.style={
        draw=black!65,
        line width=.8pt
    },
    selected/.style={
        draw=black,
        line width=1.65pt
    },
    omitted/.style={
        draw=black!40,
        line width=.65pt,
        dash pattern=on 1.7pt off 1.7pt
    },
    positive edge/.style={
        draw=positive,
        line width=.95pt,
        postaction={decorate},
        decoration={markings,
            mark=at position .56 with
                {\arrow{Stealth[length=4pt,width=3.2pt]}}
        }
    },
    negative edge/.style={
        draw=negative,
        line width=.95pt,
        postaction={decorate},
        decoration={markings,
            mark=at position .23 with
                {\arrow{Stealth[length=4pt,width=3.2pt]}},
            mark=at position .77 with
                {\arrowreversed{Stealth[length=4pt,width=3.2pt]}}
        }
    },
    value/.style={
        circle,
        draw=valueblue,
        text=valueblue,
        fill=white,
        line width=.5pt,
        minimum size=14.3pt,
        inner sep=0pt,
        text width=12.1pt,
        align=center,
        text height=1.15ex,
        text depth=.20ex,
        font=\small
    },
    degree/.style={
        rectangle,
        draw=degreeink,
        text=degreeink,
        fill=degreefill,
        line width=.6pt,
        minimum size=10.5pt,
        inner sep=0pt,
        font=\small
    },
    letter/.style={
        text=black,
        font=\small,
        inner sep=.5pt
    },
    heading/.style={
        text=black,
        font=\sffamily\bfseries\large,
        inner sep=0pt
    }
}

\newcommand{\flowLiftNumber}[1]{%
    \ifnum#1<0\relax
        \mathord{\scriptscriptstyle-}\number\numexpr-#1\relax
    \else
        #1%
    \fi
}

\newcommand{\flowLiftVertices}{%
    \coordinate (x) at (-.92,.40);
    \coordinate (w) at (0,1.19);
    \coordinate (y) at (.92,.40);
    \coordinate (u) at (0,-.52);
    \coordinate (p) at (-1.41,-.43);
    \coordinate (z) at (1.41,-.43);
}

\newcommand{\flowLiftVertexdots}{%
    \foreach \v in {p,x,w,y,u,z}
        \fill (\v) circle[radius=1.65pt];
}

\newcommand{\flowLiftHeavyloop}{%
    (u)
    .. controls (-.58,-.90) and (-.45,-1.37) .. (0,-1.37)
    .. controls (.45,-1.37) and (.58,-.90) .. (u)
}

\newcommand{\flowLiftSignedgraph}{%
    \draw[positive edge] (x)--(p);
    \foreach \v/\t in {x/w,w/y,x/u,u/y,y/z}
        \draw[negative edge] (\v)--(\t);
    \draw[negative edge] \flowLiftHeavyloop;
    \flowLiftVertexdots
}

\newcommand{\flowLiftEdgevalues}[6]{%
    \node[value] at (-1.45,.05) {$2$};
    \node[value] at (-.63,1.03) {$\flowLiftNumber{#1}$};
    \node[value] at (.63,1.03) {$\flowLiftNumber{#2}$};
    \node[value] at (-.33,.22) {$\flowLiftNumber{#3}$};
    \node[value] at (.33,.22) {$\flowLiftNumber{#4}$};
    \node[value] at (1.45,.05) {$\flowLiftNumber{#5}$};
    \node[value] at (0,-1.03) {$\flowLiftNumber{#6}$};
}

\newcommand{\flowLiftZloops}[1]{%
    \draw[#1] (z) to[out=40,in=-20,loop,min distance=11mm] (z);
    \draw[#1] (z) to[out=-50,in=-110,loop,min distance=11mm] (z);
    \node[letter] at (1.95,-1.02) {$\cdots$};
}

\newcommand{\flowLiftCopygraph}[2]{%
    \draw[#1] (x) to[bend left=22] (w) to[bend left=22] (y);
    \draw[#2] (x) to[bend right=22] (w) to[bend right=22] (y);
    \draw[#2] (x)--(u)--(y);
    \draw[#1] (y)--(z);
    \draw[#1] \flowLiftHeavyloop;
}


\begin{scope}
    \flowLiftVertices
    \node[heading] at (0,1.99) {$\psi''$ on $R''$};

    \flowLiftSignedgraph
    \flowLiftEdgevalues{1}{5}{3}{3}{4}{3}

    \node[letter,above=2pt] at (w) {$w_{xy}$};
    \node[letter,above left=1pt] at (x) {$x$};
    \node[letter,above right=1pt] at (y) {$y$};
    \node[letter,below=2.2pt] at (z) {$z$};
    \node[letter] at (-.91,-.27) {$e_0$};
    \node[letter,below=2.2pt] at (p) {$z_{e_0}$};
    \node[letter,right=3pt] at (u) {$u$};
    \node[letter] at (.62,-1.25) {$\lambda_h$};
\end{scope}

\begin{scope}[xshift=3.95cm]
    \flowLiftVertices
    \node[heading] at (0,1.99) {Start at $a(e)$};

    \flowLiftSignedgraph
    \flowLiftEdgevalues{-5}{-7}{-3}{-3}{-2}{-3}
\end{scope}

\begin{scope}[xshift=7.90cm]
    \flowLiftVertices
    \node[heading] at (0,1.99) {$K$};

    \flowLiftCopygraph{ordinary}{ordinary}
    \flowLiftZloops{ordinary}

    \foreach \v/\n in {p/0,x/1,w/2,y/2,u/2,z/D}
        \node[degree] at (\v) {$\n$};
\end{scope}

\begin{scope}[xshift=11.85cm]
    \flowLiftVertices
    \node[heading] at (0,1.99) {Factor $F$};

    \flowLiftCopygraph{selected}{omitted}
    \flowLiftZloops{selected}
    \flowLiftVertexdots
\end{scope}

\begin{scope}[xshift=15.80cm]
    \flowLiftVertices
    \node[heading] at (0,1.99) {Integer lift};

    \flowLiftSignedgraph
    \flowLiftEdgevalues{1}{-1}{-3}{-3}{4}{3}
\end{scope}

\foreach \a in {1.97,5.92,9.87,13.82}
    \draw[
        black!60,
        line width=.7pt,
        -{Stealth[length=3.8pt]}
    ] (\a-.23,1.99)--(\a+.23,1.99);

\begin{scope}[
    every node/.style={
        font=\footnotesize,
        anchor=base,
        inner sep=0pt
    }
]
    \foreach \X in {0,3.95}
        \node at (\X,-1.75) {$\mathbb{Z}_6$-flow on $R$};

    \node at (15.80,-1.75) {integer $8$-flow on $R$};
\end{scope}

\coordinate (panelsBottom) at (current bounding box.south);

\matrix[
    anchor=north,
    inner sep=0pt,
    outer sep=0pt,
    column sep=20pt,
    ampersand replacement=\&,
    font=\sffamily\small
] at ([yshift=-25pt]panelsBottom) {
    \node[value,anchor=center] (sKey) {$s$};
    \node[anchor=west] at ([xshift=4pt]sKey.east)
        {flow value}; \&

    \node[degree,anchor=center] (dKey) {$d$};
    \node[anchor=west] at ([xshift=4pt]dKey.east)
        {required degree}; \&

    \draw[selected] (0,0)--(.41,0);
    \node[anchor=west] at (.55,0)
        {add $6$ per selected copy}; \&

    \node[degree,anchor=center] (DKey) {$D$};
    \node[anchor=west] at ([xshift=4pt]DKey.east)
        {large odd demand at $z$, met by loops}; \\
};

\end{tikzpicture}
    \caption{Lifting \(\psi''\) to a nowhere-zero integer \(8\)-flow
    using a \(d\)-factor of \(K\).}
    \label{fig:example-lemma2}
\end{figure}
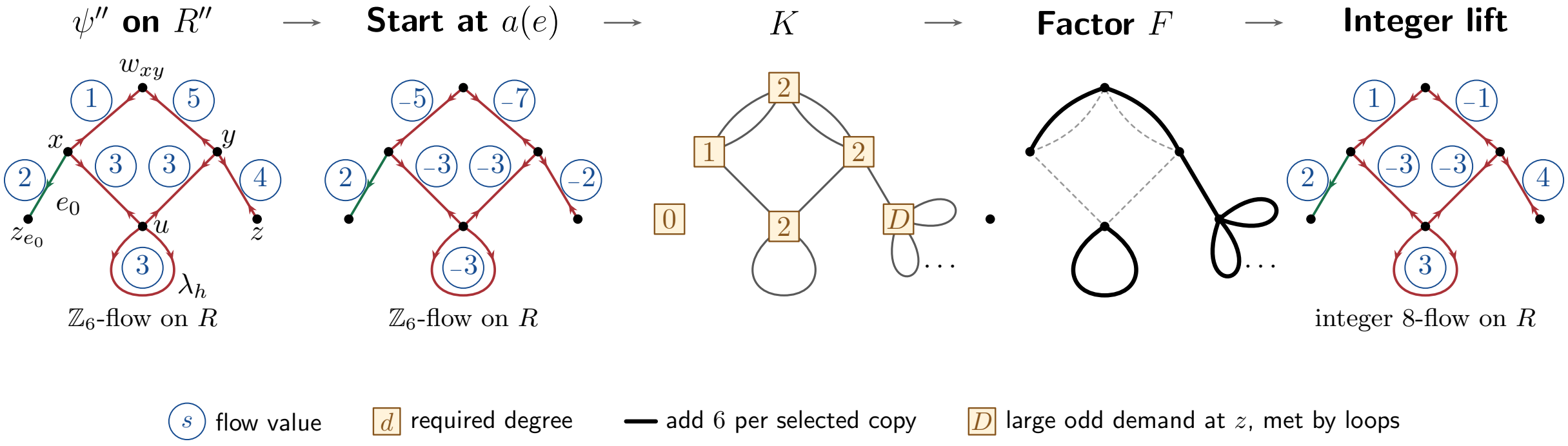

\begin{enumerate}
    \item \textit{Start with the modular flow \(\psi''\) on \(R''\).}
    The blue circles give the flow values modulo \(6\), and the fixed
    edge \(e_0\) has prescribed integer value \(2\). Consider the three
    edges at \(y\). Their ends all point away from \(y\), so each edge
    contributes its flow value there. The edge \(yw_{xy}\) has value
    \(5\), and the other two have values \(3\) and \(4\). Thus the net
    flow at \(y\) is $5+3+4=12\equiv 0\pmod 6.$

    \item \textit{Choose the starting integer value \(a(e)\) of each edge.}
    Keep \(a(e_0)=2\). For every other edge \(e\), take the smallest
    integer in \(\{\pm1,\ldots,\pm7\}\) congruent to \(\psi''(e)\)
    modulo \(6\). For \(yw_{xy}\), the possible values are
    \(-7,-1,5\), so we start at \(a(yw_{xy})=-7\). At \(y\), the
    three starting values now sum to $a(y)=-7-3-2=-12.$
    To obtain an integer flow, we must increase this sum by \(12\).

    \item \textit{Construct \(K\) and determine the required degrees.}
    Each copy of an edge \(e\) in \(K\) represents one possible
    increase of \(6\) in the value of \(e\). The edge \(yw_{xy}\)
    has two copies because it allows two such increases:
    \[
        -7 \xrightarrow{+6} -1 \xrightarrow{+6} 5.
    \]
    At \(y\), we need exactly two selected copies to bring the sum
    from \(-12\) to zero. This is the meaning of the orange square
    \(d(y)=2\). Similarly, at \(x\) the starting sum is
    \(a(x)=2-5-3=-6\), so \(d(x)=1\).

    The orange \(1\) at \(z\) records the number of selected
    \emph{nonloop} edges there. Indeed, the required degrees at all
    other vertices sum to \(7\), so the degree of \(z\) in the factor
    must be odd. The auxiliary loops at \(z\), omitted from the
    figure, each contribute \(2\) when selected. Hence the factor
    must select \(yz\), the only nonloop edge at \(z\).

    \item \textit{Choose a \(d\)-factor \(F\) of \(K\).}
    A \(d\)-factor selects copies so that exactly \(d(v)\) incidences
    are selected at each vertex \(v\), counting a loop twice. The
    fourth diagram shows the selected edges in bold, with the
    auxiliary loops at \(z\) again omitted. At \(y\), the two
    selected edges are one copy of \(yw_{xy}\) and the edge \(yz\).
    In the general proof, we obtain \(F\) by verifying the condition
    in \cref{thm:tutte}.

    \item \textit{Read off the integer flow.}
    If \(F\) selects \(j\) copies of an edge \(e\), give \(e\) the
    integer value \(a(e)+6j\). At \(y\), the selected copy of
    \(yw_{xy}\) changes its value from \(-7\) to \(-1\), and the
    selected edge \(yz\) changes its value from \(-2\) to \(4\).
    The third edge keeps its value \(-3\). The net flow at \(y\)
    is therefore
    \[
        (-1)+(-3)+4=0.
    \]
    At the subdivision vertex \(w_{xy}\), the two values are now
    \(1\) on \(xw_{xy}\) and \(-1\) on \(w_{xy}y\). We can thus
    restore the original positive edge \(xy\), directed from \(x\)
    to \(y\), with integer flow value \(1\).
\end{enumerate}

We now continue the proof, with $K$ including the auxiliary loops added at $z$. We first show that $K$ contains a $d$-factor. We then use this factor to construct our desired nowhere-zero integer $8$-flow on $(R^+,R)$.

\begin{claim}\label{claim:tuttes-conditions}
$K$ contains a $d$-factor $F$.
\end{claim}

\begin{proofc}
Fix disjoint sets $S,T\subseteq V(K)$. By \cref{thm:tutte}, it suffices to show that
\[
    \eta(S,T) := \sum_{v\in S}d(v)+\sum_{v\in T}\bigl(\deg_{K-S}(v)-d(v)\bigr)-q(S,T)\ge 0,
\]
where $q(S,T)$ counts the components $C$ of $K-(S\cup T)$ for which $d(C)+e_K(C,T)$ is odd. Here $d(C)=\sum_{v\in V(C)}d(v)$ and $e_K(C,T)$ counts the edges of $K$ joining $C$ to $T$, with multiplicity. We call such a component $C$ \emph{odd}.

First, $\eta(S,T)$ is an integer. We show that it is even. In $\sum_{v\in T}\deg_{K-S}(v)$, each edge with both ends in $T$ is counted twice, including each loop, and each edge from $T$ to a component of $K-(S\cup T)$ is counted once. Thus
\[
    \sum_{v\in T}\deg_{K-S}(v)\equiv\sum_C e_K(C,T)\pmod 2,
\]
where the sum over $C$ runs over all components of $K-(S\cup T)$. By the definition of an odd component,
\[
    q(S,T)\equiv\sum_C\bigl(d(C)+e_K(C,T)\bigr)\pmod 2.
\]
The terms $e_K(C,T)$ therefore cancel in $\eta(S,T)$. Since $\sum_{v\in V(K)}d(v)$ is even by our choice of $d(z)$, we obtain
\begin{equation}\label{eq:remaining-factor-parity}
    \eta(S,T)\equiv\sum_{v\in S}d(v)+\sum_{v\in T}d(v)+\sum_C d(C)=\sum_{v\in V(K)}d(v)\equiv 0\pmod 2.
\end{equation}

We now split the proof into two cases depending on whether $z\in S\cup T$ or not.

\noindent\textbf{Case 1.} $z\in S\cup T$.

If $z\in S$, its contribution to the left-hand side of Tutte's inequality is $d(z)$. If $z\in T$, all $d(z)$ auxiliary loops at $z$ remain in $K-S$, so $\deg_{K-S}(z)-d(z)\ge 2d(z)-d(z)=d(z)$. The other vertices contribute at least $-\sum_{v\ne z}d(v)$ in total. Since $q(S,T)\le |V(K)|$, our choice of $d(z)$ gives
\[
    \eta(S,T)\ge d(z)-\sum_{v\ne z}d(v)-q(S,T)>|V(K)|-q(S,T)\ge 0.
\]

\noindent\textbf{Case 2.} $z\notin S\cup T$.

By \eqref{eq:remaining-factor-parity}, it suffices to show that $\eta(S,T)\ge -5/3$, since a negative even integer is at most $-2$. Let $C_z$ be the component of $K-(S\cup T)$ containing $z$. For each odd component $C\ne C_z$, we will find a contribution of at least $1$ to the left-hand side of Tutte's inequality, with one possible exception. If $D=\{e_0\}$ and the endpoint of $e_0$ in $R$ belongs to $C$, we will find a contribution of at least $2/3$ for $C$. These contributions will be distinct for distinct odd components.

To see where these contributions come from, consider an edge $e\in E(R'')\setminus D$ joining a component of $K-(S\cup T)$ to $S\cup T$. If $e$ joins the component to $s\in S$, its end at $s$ points outward, so $e$ contributes $a(e)$ to $a(s)$ and hence $-a(e)/6$ to $d(s)$. If $e$ joins the component to $t\in T$, it likewise contributes $-a(e)/6$ to $d(t)$, and all $m(e)$ copies of $e$ contribute to $\deg_{K-S}(t)$. Its contribution to $\deg_{K-S}(t)-d(t)$ is therefore
\[
    m(e)-\frac{-a(e)}6=\frac{u(e)}6,
\]
where $u(e)=a(e)+6m(e)$ is the largest allowed integer value on $e$. Since $-a(e)\ge 2$ and $u(e)\ge 2$, an edge of $R''$ joining a component to either $S$ or $T$ contributes at least $1/3$ whenever $e\notin D$. Thus three distinct such edges give the contribution of $1$ that we wish to find.

We also account for the edges with both ends in $S\cup T$. For $e\notin D$, an edge between $S$ and $T$ contributes $-a(e)/6+a(e)/6=0$, since deleting $S$ removes all its copies. An edge with both ends in $S$ contributes $-2a(e)/6$, and an edge with both ends in $T$ contributes $2u(e)/6$. Both contributions are nonnegative, including when $e$ is a loop. Thus the only possible negative contribution is from $e_0$, if present. Its endpoint $z_{e_0}$ is isolated in $K$ and has $d(z_{e_0})=0$. At its endpoint in $R$, the fixed value $\ell_0$ gives a contribution of at least $-|\ell_0|/6\ge -2/3$ if that endpoint lies in $S\cup T$, and zero otherwise.

Now fix an odd component $C\ne C_z$. We consider two types of component.

\noindent\textit{Type 1.} $Y:=V(C)\cap R$ is nonempty.

The graph $G[Y]$ is connected, since suppressing the subdivision vertices on a path in $C$ between two vertices of $Y$ gives a walk in $G[Y]$. Hence $|\partial_G(Y)|\ge 3$. For each edge of $\partial_G(Y)$ other than $e_0$, we will find a distinct edge of $R''$ contributing at least $1/3$.

First consider an edge of $G[R]$ leaving $Y$. Starting at its endpoint in $Y$, follow the corresponding edge of $R''$, or the two-edge path if it was subdivided. Its other endpoint lies in $R\setminus Y$ and hence outside $C$. The first edge leaving $C$ has a copy in $K$, so its endpoint outside $C$ must lie in $S\cup T$. This gives a contribution of at least $1/3$. Distinct edges of $G[R]$ leaving $Y$ give distinct edges of $R''$ in this way.

The other edges of $\partial_G(Y)$ belong to $D$ or $H$. For each $h\in H$ with endpoint in $Y$, follow its paired path in $G[R]$ to the endpoint of its partner in $L$, and then follow that edge to $z$. After subdivision, this gives a path in $R''$ from $C$ to $z$. Consider the last edge of this path that enters $C_z$. It has a copy in $K$, so its endpoint outside $C_z$ lies in $S\cup T$. This gives a contribution of at least $1/3$ for $h$.

These last edges are distinct for all such $h$, even when we consider different odd components, since the paired paths are edge-disjoint and their partners in $L$ are distinct. Each last edge joins $S\cup T$ to $C_z$, whereas the edges found by following edges of $G[R]$ leaving $Y$ join $S\cup T$ to $C$. Thus we have found a distinct contribution of at least $1/3$ for each edge of $\partial_G(Y)$ other than $e_0$. Since $|\partial_G(Y)|\ge 3$, this gives at least $1$ for $C$, or at least $2/3$ if $e_0$ has its endpoint in $Y$.

\noindent\textit{Type 2.} $V(C)\cap R=\varnothing$.

Since $C\ne C_z$ and the isolated vertex $z_{e_0}$, if present, forms an even component whenever it lies outside $S\cup T$, the component $C$ consists of a subdivision vertex $w_{xy}$. Let $e_1,e_2$ be the two edges of $R''$ incident with $w_{xy}$. Both join $w_{xy}$ to $S\cup T$. Their residues are opposites, so the allowed integer values on $e_2$ are the negatives of those on $e_1$. In particular, they have the same multiplicity $m\ge 1$, and
\[
    a(e_2)=-u(e_1)=-a(e_1)-6m.
\]
It follows that $a(w_{xy})=a(e_1)+a(e_2)=-6m$ and hence $d(w_{xy})=m$. If one edge goes to $S$ and the other to $T$, then $d(C)+e_K(C,T)=m+m$ is even, contrary to our choice of $C$. Thus both edges go to the same set. If both go to $S$, their contributions sum to $(-a(e_1)-a(e_2))/6=m$. If both go to $T$, their contributions sum to $(u(e_1)+u(e_2))/6=m$. In either case, the two edges give a contribution of at least $1$ for $C$.

We now add the contributions. Each edge we used joins $S\cup T$ to the odd component for which it was chosen, except for the edges entering $C_z$ along the paired paths. We have seen that these latter edges are all distinct and are used only for their respective edges in $H$. Thus no contribution has been used for two odd components.

There are at least $q(S,T)-1$ odd components other than $C_z$. If $e_0$ is present and its endpoint in $R$ lies in $S\cup T$, each of these components gives at least $1$, and $e_0$ contributes at least $-2/3$. Hence
\[
    \eta(S,T)\ge \bigl(q(S,T)-1\bigr)-\frac23-q(S,T)=-\frac53.
\]
Otherwise, $e_0$ gives no negative contribution, and at most one of these components falls short of $1$. Since it falls short by at most $1/3$, we have
\[
    \eta(S,T)\ge \bigl(q(S,T)-1\bigr)-\frac13-q(S,T)=-\frac43.
\]
Thus $\eta(S,T)\ge -5/3$ in Case~2. By \eqref{eq:remaining-factor-parity}, $\eta(S,T)\ge 0$. Tutte's inequality therefore holds for every pair of disjoint sets $S,T\subseteq V(K)$, and \cref{thm:tutte} gives a $d$-factor $F$ of $K$.
\end{proofc}

Let $F$ be a $d$-factor of $K$, and discard the auxiliary loops at $z$. For each $e\in E(R'')$, let $j(e)$ be the number of copies of $e$ selected by $F$, and set $\varphi''(e)=a(e)+6j(e)$. Since $0\le j(e)\le m(e)$, each $\varphi''(e)$ is an allowed integer value in $\{\pm1,\ldots,\pm7\}$. For every $v\in R$ and every subdivision vertex $v=w_{xy}$, the net flow at $v$ is now
\[a(v)+6\deg_F(v)=a(v)+6d(v)=0.\]
Indeed, each selected incidence at $v$ increases the net flow at $v$ by $6$, with a selected loop counted twice.

We now define $\varphi$ on $R^+$ by restoring the original edges. For each positive edge $xy$ directed from $x$ to $y$, conservation at $w_{xy}$ gives $\varphi''(xw_{xy})+\varphi''(yw_{xy})=0$. Thus setting $\varphi(xy)=\varphi''(xw_{xy})$ preserves the contributions at both $x$ and $y$. For each negative edge of $G[R]$, we keep its value if we kept its original bidirection and negate its value if we reversed it.

It remains to restore the cut edges. If $D=\{e_0\}$, then $m(e_0)=0$, so $\varphi(e_0)=a(e_0)=\ell_0$. For each $h\in H$ with endpoint $v\in R$, the loop $\lambda_h$ has value $-3$ or $3$ and therefore contributes $-6$ or $6$ at $v$. Give $h$ the value that yields this same contribution at $v$ in its original bidirection. Thus $\varphi(h)$ is heavy. For each $f\in L$ with endpoint $v\in R$, its copy $vz$ has value in $\{\pm2,\pm4\}$. Set $\varphi(f)=\varphi''(vz)$ if $f$ points away from $v$, and set $\varphi(f)=-\varphi''(vz)$ if $f$ points toward $v$. Thus $\varphi(f)$ is light and its contribution at $v$ is preserved. Since restoring the edges preserves the net flow at every vertex in $R$, $\varphi$ is the desired nowhere-zero $8$-flow on $(R^+,R)$. This completes the proof.
\end{proof}

\section{Proof of \cref{lem:piece-extension} }\label{sec:lemma1}
Let $G$ be a connected cubic signed graph with a fixed bidirection, and let $P$ be a cut-piece of $G$ such that $G[P]$ contains an unbalanced cycle. We split the proof into its three statements.

\begin{proof}[Proof \cref{lem:piece-extension}(1)]
    Let $s$ be a light integer and suppose that $\partial(P)=\{e\}$. Let \(u\) be the endpoint of \(e\) in \(P\). We claim that \(P=\{u\}\). If not, let $P'=P\setminus\{u\}\neq \varnothing$. Since $|\partial(P)|=1$, then any edge in $\partial(P')$ is incident to $u$ and since $G$ is cubic, we have that \(|\partial(P')|\leq2\), contrary to the minimality of \(P\) as a cut-piece. Hence \(P=\{u\}\).

   Then, \(P=\{u\}\) with a negative loop $\lambda_u$ since $G$ is cubic and $G[P]$ is unbalanced. Suppose that the orientation of the negative edge goes towards $u$. Set $\varphi(e)=s$. Since both ends of $\lambda_u$ contribute equally at $u$, we may choose $\varphi(\lambda_u)\in\{\pm s/2\}$ so that the net flow at $u$ is zero. Since $s$ is light, we have $\varphi(\lambda_u)\in\{\pm1,\pm2\}$, as desired.
\end{proof}

\begin{proof}[Proof of \cref{lem:piece-extension}(2)]
Write $\partial(P)=\{e,f\}$, and let $u$ and $v$ be the endpoints in $P$ of $e$ and $f$, respectively. Fix a heavy integer $s$ and a light integer $t$. We wish to construct a nowhere-zero $8$-flow $\varphi$ on $(P^+,P)$ such that $\varphi(e)=s$ and $\varphi(f)=t$.

Let $B=G[P]$. Since $P$ is a cut-piece and $G$ is connected, $B$ is connected. Moreover, $B$ is bridgeless. Indeed, if $g$ is a bridge of $B$, then since $|\partial(P)|=2$, some component of $B-g$ has vertex set $P'$ incident with at most one edge of $\partial(P)$. Thus $|\partial(P')|\leq 2$, contradicting the minimality of $P$. It also follows that $u\neq v$, since otherwise $u$ has degree one in $B$ and its incident edge is a bridge. Hence both $u$ and $v$ have degree two in $B$.

We first obtain a modular $\mathbb Z_6$-flow in $P$ that agrees with $t$ on $f$ as follows.

\begin{enumerate}
    \item \textit{Construct \(P'\).}
    We first seek a modular flow whose value on \(f\) is congruent
    to \(t\) modulo \(6\). Starting from \(B\), add a copy of \(f\)
    joining \(v\) to a new vertex \(z_f\), retaining the original
    bidirection of \(f\). Add a negative loop \(\lambda_f\) at \(z_f\).
    Call the resulting signed graph \(P'\).

    \item \textit{Verify that \(P'\) is flow-admissible.}
    If we delete an edge of \(B\), the graph remains connected
    because \(B\) is bridgeless, and it still contains the negative
    loop \(\lambda_f\). If we delete \(\lambda_f\), the graph remains
    connected and contains an unbalanced cycle in \(B\). Finally,
    deleting \(f\) leaves two components. One contains \(\lambda_f\),
    and the other is \(B\), which contains an unbalanced cycle.
    Thus \(P'\) is flow-admissible by \cref{prop:flow-admissible}.

\item \textit{Find the possible residues on $f$.} By \cref{thm:DeVosetal}, $P'$ admits a nowhere-zero $\mathbb{Z}_2\times\mathbb{Z}_3$-flow, which we view as a $\mathbb{Z}_6$-flow $\psi$. Since both ends of the negative loop $\lambda_f$ contribute equally at $z_f$, flow conservation gives $\psi(f)\equiv\pm2\psi(\lambda_f)\pmod{6}$. Hence $\psi(f)$ is even and nonzero, so $\psi(f)\in\{2,4\}$.

    \item \textit{Choose the sign of the flow.}
    Since \(t\in\{\pm2,\pm4\}\), its residue modulo \(6\) is also
    \(2\) or \(4\). If \(\psi(f)\equiv t\pmod 6\), keep \(\psi\).
    Otherwise, replace \(\psi\) by \(-\psi\) on all of \(P'\).
    This preserves conservation at every vertex and interchanges
    the residues \(2\) and \(4\) on \(f\). Denote the chosen flow
    again by \(\psi\). We now have \(\psi(f)\equiv t\pmod 6\).

    \item \textit{Return to the piece \(P\).} Delete \(\lambda_f\) and restore \(f\) to its original endpoint outside \(P\). Give the cut edges \(e\) and \(f\) their fixed integer values \(s\) and \(t\), respectively. Since \(s\equiv 0\pmod 6\), the contribution of \(e\) at \(u\) is zero modulo \(6\). Since \(t\equiv\psi(f)\pmod 6\), the contribution of \(f\) at \(v\) is unchanged modulo \(6\). Thus conservation holds modulo \(6\) at every vertex of \(P\), and every internal edge of \(B=G[P]\) retains its nonzero value in \(\mathbb Z_6\).
\end{enumerate}

We now use the same subdivision and choice of integer representatives as in the proof of \cref{lem:remaining-extension}. Let $P''$ be obtained from $B$ by subdividing each positive edge $xy$ once, and we denote the middle vertex as $w_{xy}$. Make every edge of $P''$ negative and direct both ends outward. Now, we extend the $\mathbb Z_6$-flow $\psi$ to $P''$. For a positive edge $xy$ directed from $x$ to $y$, give $xw_{xy}$ flow value $\psi(xy)$ and $yw_{xy}$ flow value $-\psi(xy)$, clearly the flow conservation is preserved in the endpoints and in the middle vertex of a positive edge. For each original negative edge, negate its flow value if we reverse its bidirection. Write $\psi''(g)$ for the resulting $\mathbb Z_6$-flow on each $g\in E(P'')$. We keep the two cut edges separate, since their integer values $s$ and $t$ are already fixed.

\begin{figure}[h!]
  \centering
  \includegraphics[width=.9\textwidth]{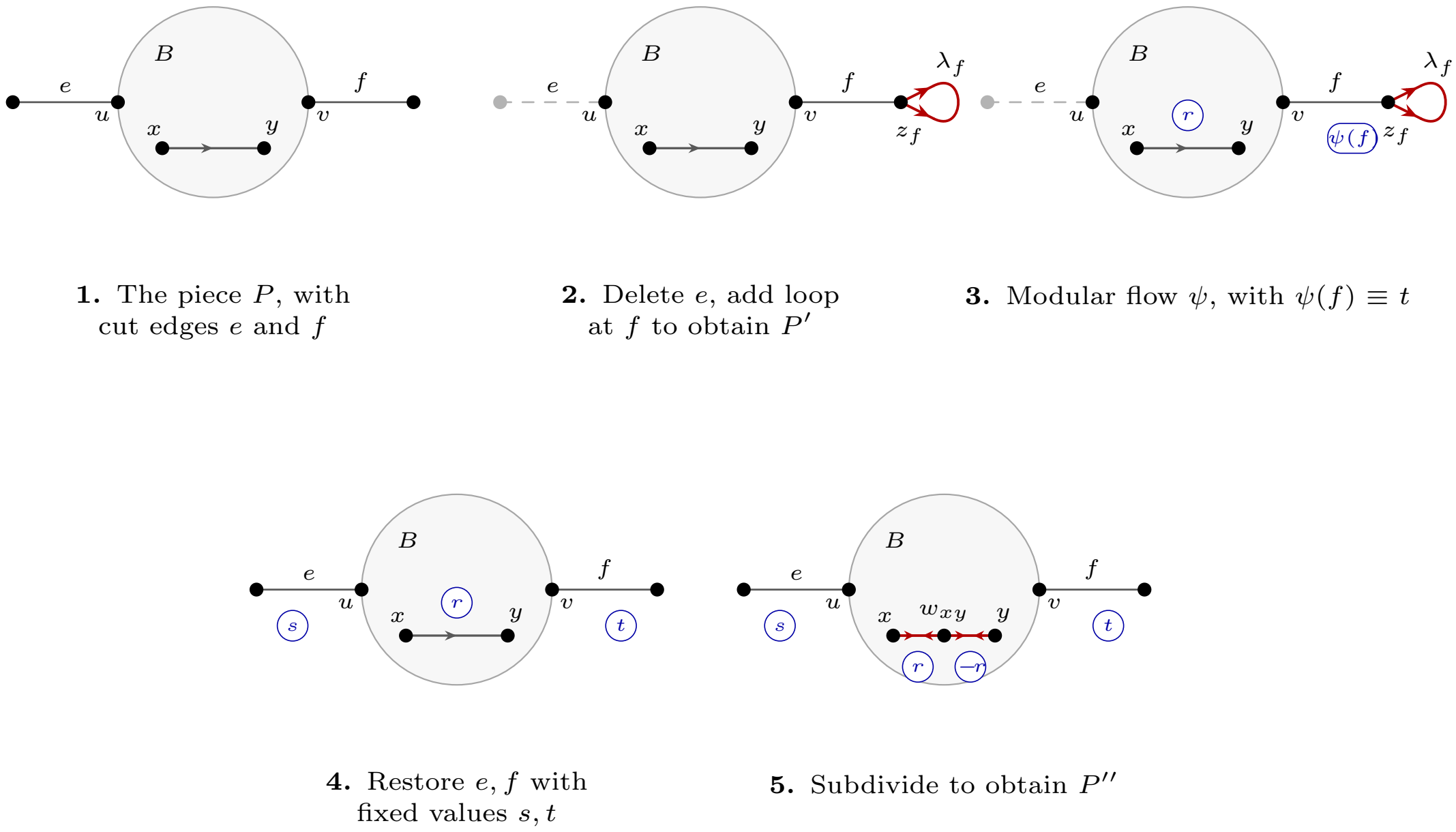}
  \caption{The construction of $P''$.}
  \label{fig:piece-construction}
\end{figure}

For each $g\in E(P'')$, let $a(g)$ and $u(g)$ be the smallest and largest integers in $\{\pm1,\ldots,\pm7\}$ congruent to $\psi''(g)$ modulo $6$. We define a new graph $K$ with the same set of vertices of $P''$; and for every edge $g\in E(P'')$ with endpoint $x,y$, we put $m(g)=(u(g)-a(g))/6$ edges in $K$ with endpoints $x,y$. For each $x\in V(K)$, let $b(x)$ be the contribution of $e$ at $u$ if $x=u$, the contribution of $f$ at $v$ if $x=v$, and zero otherwise, using the fixed values $s$ and $t$ in the original bidirection. Thus $|b(u)|=6$ and $|b(v)|=|t|$. For each \(x\in V(K)\), define.
\[a(x)=b(x)+\sum_{g\ni x}a(g) \qquad\text{and}\qquad d(x)=-\frac{a(x)}6,\]
 where the sum counts both ends of a loop. Since
\(a(g)\equiv\psi''(g)\pmod 6\) for each internal edge \(g\),
flow conservation at \(x\) gives
\[
a(x)\equiv b(x)+\sum_{g\ni x}\psi''(g)\equiv 0\pmod 6.
\]
Thus \(a(x)\) is divisible by \(6\), so \(d(x)\) is an integer. We claim that \(d(x)\geq 0\) for every \(x\in V(K)\).
Since \(d(x)=-a(x)/6\), it suffices to show that \(a(x)\leq 0\).
By the choice of the smallest representatives, \(a(g)\leq -2\)
for every \(g\in E(P'')\). If \(x\notin\{u,v\}\), then \(b(x)=0\),
so \(a(x)\leq 0\). If \(x\in\{u,v\}\), then \(b(x)\leq 6\) and
\(x\) has exactly two internal incidences. Hence
\[
a(x)\leq 6-2-2=2.
\]
Since \(a(x)\) is a multiple of \(6\), it follows that \(a(x)\leq 0\)
in this case as well. Thus \(d(x)\) tells us how many increments of \(6\) are needed in total at \(x\) to bring its initial sum \(a(x)\) to zero. We seek a spanning subgraph \(F\) of \(K\) such that
\(\deg_F(x)=d(x)\) for every vertex \(x\). Each edge of \(F\)
is a copy of some edge \(g\) of \(P''\). For each copy of \(g\)
in \(F\), we add \(6\) to the value on \(g\), starting from
\(a(g)\). The resulting sum at each vertex \(x\) is then
\(a(x)+6\deg_F(x)=0\), as required.

For such a subgraph \(F\) to exist, the sum of the required degrees
must be even. In the next claim, we show that we can achieve this parity condition by modifying \(\psi\) if necessary while preserving its value on \(f\), this claim was not necessary in the proof of Lemma~\ref{lem:remaining-extension} since we choose $d(z)$ as we wanted. We then verify the conditions of Tutte's factor theorem to
obtain the desired subgraph.

\begin{figure}[h!]
  \centering
  \includegraphics[width=.7\textwidth]{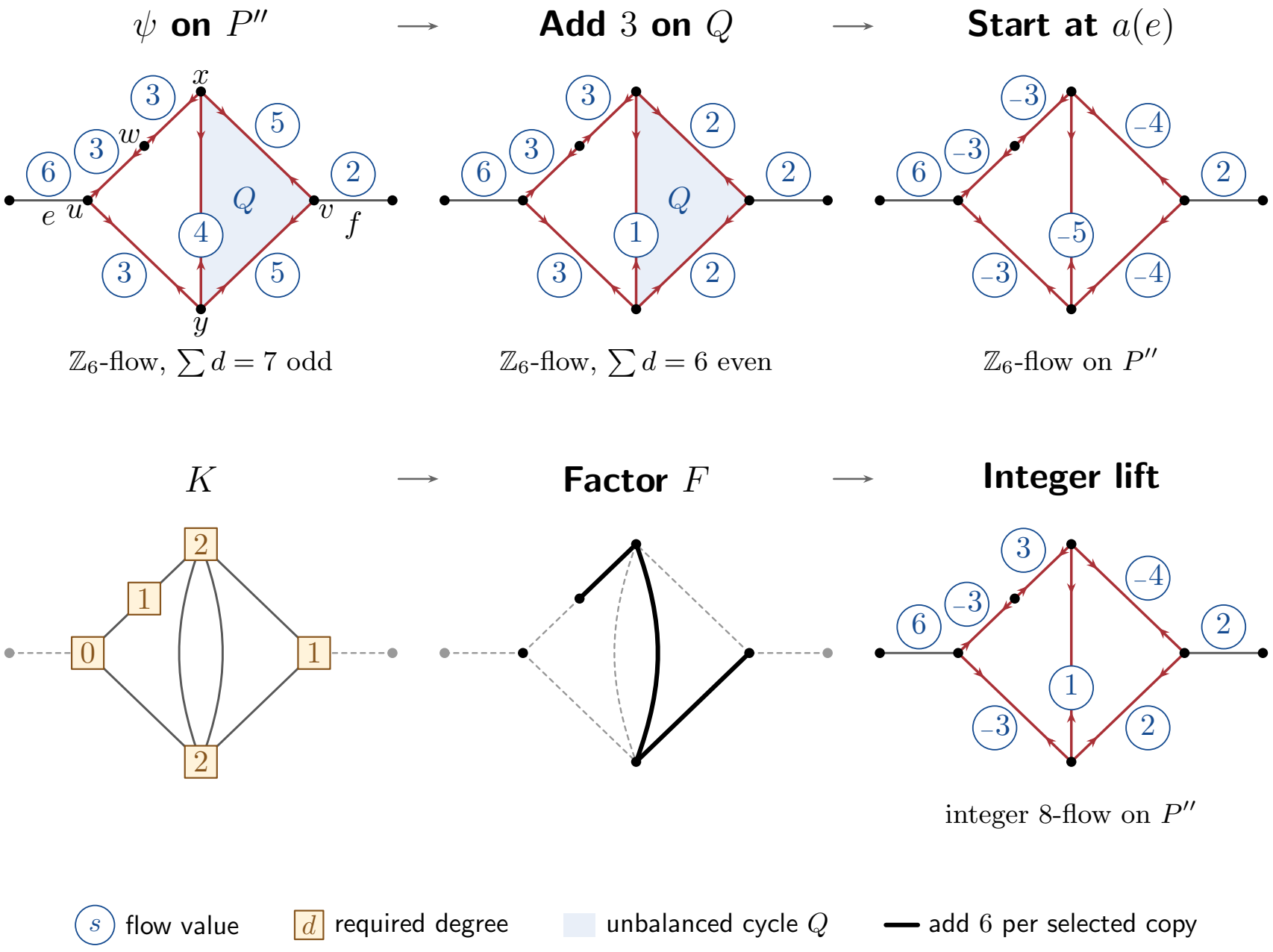}
  \caption{Fixing the parity of the required degrees by adding $3$ along an
  unbalanced cycle $Q$, and lifting the resulting flow.}
  \label{fig:piece-parity}
\end{figure}

Write \(d_\psi(x)\) for the required degree at \(x\) obtained from
the modular flow \(\psi\). Before applying Tutte's factor theorem,
we need the sum of the required degrees to be even, since it must
be the sum of the degrees of a spanning subgraph of \(K\).

\begin{claim} \label{claim:changeflowparity}
There exists a nowhere-zero \(\mathbb Z_6\)-flow \(\psi'\) on \(P'\)
such that \(\psi'(f)=\psi(f)\) and
\[
    \sum_{x\in V(P'')}d_{\psi'}(x)\equiv 0\pmod 2.
\]
\end{claim}

\begin{proofc}
If the sum is already even, take \(\psi'=\psi\). Suppose that it is
odd. Summing \(6d_\psi(x)=-a(x)\) over \(V(P'')\), we count the
starting value of each internal edge twice, once at each end. The
two cut edges contribute \(b(u)+b(v)\). Hence
\begin{equation}
    3\sum_{x\in V(P'')}d_\psi(x)
    =-\sum_{g\in E(P'')}a(g)-\frac{b(u)+b(v)}{2}.
    \label{eq:piece-degree-sum}
\end{equation}
The last term is an integer and is fixed throughout the proof.

We need to change the parity of the left-hand side of \eqref{eq:piece-degree-sum}. Therefore, we study the contribution of an original edge of $B$ to the first sum on the right since the second term is fixed. A positive edge $xy$ was replaced by two edges $xw$ and $wy$ with opposite values modulo \(6\). The values $a(xw)$ and $a(wx)$ have the same
parity, so their sum is even, therefore we cannot change the parity of the first term by modifying positive edges. A negative edge \(g\) contributes $a(g)$ value of the same parity as \(\psi(g)\), whether or not its bidirection was reversed. Thus, to change the parity
of the left-hand side of \eqref{eq:piece-degree-sum}, it suffices to change the parity of \(\psi(g)\) on an odd number of negative edges of \(B\).

We know that unbalanced cycles have odd number of negative edges, therefore we would like to find it and push a flow in the unbalanced cycle such that the new flow is nowhere-zero $\mathbb{Z}_6$. 

Consider the set $B' = \{e\in E(B): \psi(e)\in \{1,2,4,5\}\}$. Since \(\psi(f)\in \{1,2,4,5\}\), the flow conservation at \(v\) implies
that at least one edge of $B'$ is incident with \(v\).
Let \(A\) be a component of $G[B']$ containing \(v\).

If \(A\) were balanced, we could perform a sequence of switches so that every edge of \(A\) is positive. Then the sum of $\delta_B(A)$ has value zero modulo \(3\). We know that every edge in $\delta_B(A)\setminus \{f\}$ has value zero modulo \(3\), but then $f$ has nonzero modulo \(3\), a contradiction. Hence \(A\) contains an unbalanced cycle \(Q\).

In the original bidirection of \(P'\), define
\[
    \psi'(g)=
    \begin{cases}
        \psi(g)+3, & g\in E(Q),\\
        \psi(g),   & g\notin E(Q),
    \end{cases}
    \qquad\text{in }\mathbb Z_6.
\]
At each vertex of \(Q\), the two cycle incidences each change the
net flow by \(3\) modulo \(6\), since \(-3=3\) in \(\mathbb Z_6\).
Thus conservation is preserved. Every edge of \(Q\) still has
nonzero value modulo \(3\), so \(\psi'\) is nowhere zero. Also,
\(Q\) lies in \(B\), so \(\psi'(f)=\psi(f)\).

Adding \(3\) changes the parity of the value on every edge of \(Q\).
Since \(Q\) has an odd number of negative edges, the right-hand
side of \eqref{eq:piece-degree-sum} changes parity. As \(3\) is
odd, the sum of the required degrees changes parity as well. It was odd for \(\psi\), so it is even for \(\psi'\).
\end{proofc}

From now on, use the modular flow given by Claim~\ref{claim:changeflowparity}, and let
\(a(g)\), \(u(g)\), \(m(g)\), \(K\), and \(d\) be the quantities
obtained from this choice. In particular, \(d(V(K))\) is even,
where \(d(X)=\sum_{x\in X}d(x)\).

\begin{claim} \label{claim:tuttes-conditions1}
\(K\) contains a \(d\)-factor.
\end{claim}

\begin{proofc}
Let \(S,T\subseteq V(K)\) be disjoint, and let \(\mathcal C\) be
the set of components of \(K-S-T\). Call \(C\in\mathcal C\)
\emph{odd} if \(d(V(C))+e_K(C,T)\) is odd, and let \(q(S,T)\)
be the number of odd components. By \cref{thm:tutte}, it suffices
to prove that
\[
    \eta(S,T):=
    d(S)-d(T)+\sum_{x\in T}\deg_{K-S}(x)-q(S,T)\geq 0.
\]

Exactly as in the proof of Claim~\ref{claim:tuttes-conditions}, $\eta(S,T)\equiv\sum_{x\in V(K)}d(x)\pmod 2$, which is even.

\noindent\textbf{Case 1. If \(S=T=\varnothing\).} 

Therefore \(K\) is the only component. Indeed,
\(P''\) is connected and each of its edges has at least one copy
in \(K\). Since \(d(V(K))\) is even, this component is not odd.
Thus \(q(S,T)=0\) and \(\eta(S,T)=0\). 

\noindent\textbf{Case 2. If \(S\cup T\ne\varnothing\).} 

For each odd component \(C\), we will find a contribution of at least \(1\) to the left-hand side of Tutte's inequality, except that a component containing \(u\) or \(v\) may receive only \(2/3\). These contributions will be distinct for distinct odd components.

Exactly as in the proof of Claim~\ref{claim:tuttes-conditions}, an edge \(g\) of \(P''\) joining a component of \(K-(S\cup T)\) to \(s\in S\) contributes \(-a(g)/6\) to \(d(s)\), and an edge joining a component to \(t\in T\) contributes $m(g)-\frac{-a(g)}6=\frac{u(g)}6$ to \(\deg_{K-S}(t)-d(t)\). Since \(-a(g)\ge2\) and \(u(g)\ge2\), every such edge contributes at least \(1/3\). Every edge of \(P''\) leaving a component has its other end in \(S\cup T\), since it has at least one copy in \(K\). Edges between \(S\) and \(T\) contribute \(0\), and edges with both ends in \(S\), or both ends in \(T\), contribute \(-2a(g)/6\ge0\), respectively \(2u(g)/6\ge0\).

Thus the only possible negative contributions come from the fixed values on the two cut edges. These edges are not edges of \(P''\), so they have no copies in \(K\) and never contribute to \(\deg_{K-S}\). Their fixed values, however, enter the demands of their ends. Let \(b(u)\) and \(b(v)\) be the contributions of the heavy and the light cut edge at \(u\) and at \(v\), respectively, so that \(|b(u)|=|s|=6\) and \(|b(v)|=|t|\le4\).

\[
    a(u)=b(u)+\sum_{g\ni u}a(g)
    \qquad\text{and hence}\qquad
    d(u)=-\frac{b(u)}6+\sum_{g\ni u}\frac{-a(g)}6,
\]

The term $\sum_{g\ni u}\frac{-a(g)}6$ were accounted for above, so the heavy cut edge contributes only the term \(-b(u)/6\) to \(d(u)\). If \(u\in S\), then \(d(u)\) appears in \(\eta(S,T)\) with a plus sign, and this term contributes \(-b(u)/6\). If \(u\in T\), then \(d(u)\) appears with a minus sign, and this term contributes \(b(u)/6\). In both cases the contribution is at least \(-|b(u)|/6=-1\). If \(u\notin S\cup T\), then \(d(u)\) does not appear in \(\eta(S,T)\), and the heavy cut edge contributes nothing. The same argument at \(v\) shows that the light cut edge contributes at least \(-|b(v)|/6=-|t|/6\ge-2/3\) if \(v\in S\cup T\), and nothing otherwise.

Now fix an odd component \(C\). There are three types of component.

\noindent\textit{Type 1.} \(C\) consists of a single subdivision vertex \(s_0\). Let \(g_1,g_2\) be the two edges of \(P''\) at \(s_0\); both join \(s_0\) to \(S\cup T\). Exactly as in Type~2 of the proof of Claim~\ref{claim:tuttes-conditions}, they have the same multiplicity \(m\ge1\) and \(d(s_0)=m\). Since \(C\) is odd, both edges go to \(S\) or both go to \(T\), and in either case they contribute \(m\ge1\) for \(C\).

\noindent\textit{Type 2.} \(C\) contains \(u\) or \(v\). Since \(B\) is bridgeless, so is \(P''\). Since \(S\cup T\ne\varnothing\), we have \(V(C)\ne V(K)\). Hence at least two edges of \(P''\) leave \(C\), and they contribute at least \(2/3\) for \(C\).

\noindent\textit{Type 3.} \(C\) contains an original vertex but neither \(u\) nor \(v\). Put \(Y=V(C)\cap P\). As in Type~1 of the proof of
Claim~\ref{claim:tuttes-conditions}, \(G[Y]\) is connected, so \(|\partial_G(Y)|\ge3\) by the cut property of \(P\). Since \(u,v\notin Y\), all edges of \(\partial_G(Y)\) lie in \(B\). Following each of them from its end in \(Y\), in \(P''\), gives a distinct edge leaving \(C\). Hence \(C\) receives at least \(1\).

We now add the contributions. Consider \(u\). If \(u\in S\cup T\), the heavy
cut edge contributes at least \(-1\), and \(u\) lies in no component of
\(K-(S\cup T)\). If \(u\notin S\cup T\), the heavy cut edge contributes
nothing, and the component containing \(u\) receives at least \(2/3\), so it
falls short of \(1\) by at most \(1/3\). Thus \(u\) causes a total loss of at
most \(1\). Similarly, \(v\) causes a total loss of at most \(2/3\). Every other
odd component receives at least \(1\). Hence
\[
    \eta(S,T)\ \ge\ q(S,T)-1-\frac23-q(S,T)=-\frac53 .
\]

Together with Case~1, this gives \(\eta(S,T)\ge-5/3\) for all disjoint \(S,T\subseteq V(K)\). We noted that \(\eta(S,T)\) is even, so \(\eta(S,T)\ge0\). Thus Tutte's inequality holds, and \cref{thm:tutte} gives a \(d\)-factor \(F\) of \(K\).
\end{proofc}

Let \(F\) be a \(d\)-factor of \(K\) given by Claim~\ref{claim:tuttes-conditions1} . For each \(g\in E(P'')\),
let \(j(g)\) be the number of copies of \(g\) in \(F\), and give
\(g\) the integer value \(a(g)+6j(g)\). Since
\(0\leq j(g)\leq m(g)\), this is one of the allowed nonzero
integer values in \([-7,7]\). Keep the fixed values \(s\) on
\(e\) and \(t\) on \(f\). At each \(x\in V(P'')\), the net flow
is now
\[
    a(x)+6\deg_F(x)=a(x)+6d(x)=0.
\]
In particular, the two values at each subdivision vertex are
opposites, so we may restore the original positive edge. We also
restore the original bidirection of each negative edge, negating
its value if its bidirection was reversed. These operations preserve
the contributions at every original vertex. We have therefore
obtained a nowhere-zero integer \(8\)-flow \(\varphi\) on
\((P^+,P)\) with \(\varphi(e)=s\) and \(\varphi(f)=t\), as required.
\end{proof}

\color{black}

\begin{proof}[Proof of \cref{lem:piece-extension}(3)]
Write $\partial(P)=\{e,f\}$, and let $s$ be the desired light integer on $e$. Since $P$ is a cut-piece of the connected graph $G$, $G[P]$ is connected and every nonempty proper subset $Y\subsetneq P$ satisfies $|\partial(Y)|\ge 3$. We apply \cref{lem:remaining-extension} with $R=P$, $D=\{e\}$, $H=\varnothing$, and $L=\{f\}$, taking $\ell_0=s$ on $e$. Indeed, $|D\cup L|=2$, and since $H=\varnothing$, there are no paths to choose. The resulting nowhere-zero $8$-flow $\varphi$ on $(P^+,P)$ satisfies $\varphi(e)=s$ and $\varphi(f)$ is light, as required.
\end{proof}

This completes all three statements and completes the proof of \cref{lem:piece-extension}.

\section{Proof of \cref{main}}\label{sec:mainproof}

Suppose that \cref{main} is false. By the standard reduction to cubic graphs (see \cite[Theorem~2.3]{N}), there is a connected cubic counterexample. Choose such a counterexample $G$ with as few vertices as possible. By the theorem of DeVos, Nurse, and \v{S}\'amal~\cite[Theorem~3]{DNS}, $G$ has an edge cut of size one or two. For a much shorter proof of this theorem using the tools developed in this paper, see Appendix~\ref{appendix-3ec}.

\begin{claim}\label{balancedshore}
Let $X$ be a nonempty proper subset of $V(G)$ such that $G[X]$ is connected. If $|\partial(X)|\leq 2$, then $G[X]$ contains an unbalanced cycle.
\end{claim}

\begin{proofc}
Suppose first that $\partial(X)=\{e\}$. Since $G$ is flow-admissible, $e$ belongs to a signed circuit. As $e$ is a bridge, this circuit must be a barbell whose two unbalanced cycles lie in different components of $G-e$. In particular, $G[X]$ contains an unbalanced cycle.

Now suppose that $\partial(X)=\{u_1v_1,u_2v_2\}$, where $u_1,u_2\in X$. Write $H=G[X]$, and suppose that $H$ is balanced. Switch so that all edges of $H$ are positive, and orient the two cut edges with opposite incidence signs at $u_1$ and $u_2$. Fix a nowhere-zero integer flow $\psi$ on $G$ with this bidirection. Summing the contributions over $X$, every edge of $H$ contributes zero to the sum, so the contributions of the two cut edges are opposite. Thus $\psi(u_1v_1)=\psi(u_2v_2)$.

Replace $H$ and the two cut edges by a single edge $e=v_1v_2$, retaining the incidence signs at $v_1$ and $v_2$. If $v_1=v_2$, then $e$ is a loop. Giving $e$ the common value of the two cut edges under $\psi$ yields a nowhere-zero integer flow on the resulting graph. This graph is connected and cubic and has fewer vertices than $G$, so by minimality it has a nowhere-zero integer $8$-flow. Let $t$ be its value on $e$.

It remains to restore $H$ with value $t$ on both cut edges. Add a positive edge $h=u_1u_2$ to $H$, giving it the incidence signs of the cut edges at $u_1$ and $u_2$, respectively. The restriction of $\psi$ to $H$ extends to a nowhere-zero integer flow on $H+h$ by giving $h$ the common value of the two cut edges under $\psi$. Since every edge of $H+h$ is positive, it follows that $H+h$ is bridgeless.

By Jaeger's theorem~\cite{J}, $H+h$ has a nowhere-zero $\mathbb{Z}_2\times\mathbb{Z}_2\times\mathbb{Z}_2$-flow. Choose a basis so that its value on $h$ has coordinates $(b_0,b_1,b_2)$, where $|t|=b_0+2b_1+4b_2$. The support of each coordinate is an even subgraph. For each $i\in\{0,1,2\}$, orient an Euler tour in each nontrivial component of the support of coordinate $i$ to obtain an integer flow $g_i$ with values in $\{0,\pm1\}$. Whenever $b_i=1$, choose the direction of the tour containing $h$ so that $g_i(h)$ has the sign of $t$. Then $g=g_0+2g_1+4g_2$ has value $t$ on $h$. On each edge, at least one coordinate is nonzero, and the largest nonzero weight exceeds the sum of all smaller weights. Thus $1\leq |g(f)|\leq 7$ for every $f\in E(H+h)$.

Deleting $e$ and $h$ and giving both original cut edges value $t$ now yields a nowhere-zero integer $8$-flow on $G$, contrary to the choice of $G$.
\end{proofc}

Since each cut-piece $P$ of $G$ induces a connected subgraph, Claim~\ref{balancedshore} implies that $G[P]$ contains an unbalanced cycle, so \cref{lem:piece-extension} applies to every cut-piece of $G$. Since $G$ has an edge cut of size one or two, $G$ has at least one cut-piece. Let $(P_1,\dots,P_m,R_1,\dots,R_k)$ be a cut-piece partition of $G$, and let $Q$ be the associated cut-piece graph.

\begin{claim}\label{claim:remaining-component-exists}
At least one vertex of $G$ lies outside $P_1\cup\cdots\cup P_m$. In particular, $k\geq 1$.
\end{claim}

\begin{proofc}
Suppose for contradiction that $P_1\cup\cdots\cup P_m=V(G)$. Then $Q$ is connected, and each vertex $P_i$ has degree $|\partial(P_i)|\in\{1,2\}$. Hence $Q$ is a path or a cycle.

Suppose first that $Q$ is a path, and relabel the cut-pieces so that $P_1,\dots,P_m$ occur in this order along the path. For $1\leq i<m$, let $e_i$ be the edge joining $P_i$ to $P_{i+1}$. Since $\partial(P_1)=\{e_1\}$, Lemma~\ref{lem:piece-extension}(1) gives a nowhere-zero $8$-flow on $(P_1^+,P_1)$ with value $2$ on $e_1$. Now consider $P_2,\dots,P_{m-1}$ in order. At each $P_i$, we have $\partial(P_i)=\{e_{i-1},e_i\}$, and the flow on $(P_{i-1}^+,P_{i-1})$ has assigned a light value to $e_{i-1}$. By Lemma~\ref{lem:piece-extension}(3), we can choose a nowhere-zero $8$-flow on $(P_i^+,P_i)$ with this same value on $e_{i-1}$ and a light value on $e_i$. Finally, $\partial(P_m)=\{e_{m-1}\}$, so Lemma~\ref{lem:piece-extension}(1) gives a nowhere-zero $8$-flow on $(P_m^+,P_m)$ with the light value already assigned to $e_{m-1}$. The flows agree on every edge joining consecutive cut-pieces, so we can glue them to obtain a nowhere-zero integer $8$-flow on $G$, contrary to the choice of $G$.

Now suppose that $Q$ is a cycle, and write it as $P_1,e_1,P_2,e_2,\dots,P_m,e_m,P_1$ in cyclic order. By Lemma~\ref{lem:piece-extension}(2), choose a nowhere-zero $8$-flow on $(P_1^+,P_1)$ with value $6$ on $e_m$ and value $2$ on $e_1$. As in the path case, apply Lemma~\ref{lem:piece-extension}(3) to $P_2,\dots,P_{m-1}$ in order, each time keeping the light value already assigned to $e_{i-1}$ and obtaining a light value on $e_i$. When we reach $P_m$, the edge $e_{m-1}$ has a light value and $e_m$ has value $6$. Thus Lemma~\ref{lem:piece-extension}(2) gives a nowhere-zero $8$-flow on $(P_m^+,P_m)$ with the values already assigned to both edges. The flows agree on every edge joining consecutive cut-pieces, so we can glue them to obtain a nowhere-zero integer $8$-flow on $G$, contradicting our choice of $G$.
 \end{proofc}
 
By Claim~\ref{claim:remaining-component-exists}, we have $k\geq 1$. Since each $P_i$ has degree at most two in $Q$, every component of $Q-\{R_1,\dots,R_k\}$ is a path or a cycle, allowing a single vertex as a path. If such a component were a cycle, then each vertex on the cycle would already have degree two on the cycle. Thus no edge of $Q$ would join the cycle to the rest of $Q$, contradicting the connectedness of $Q$ since $R_1$ lies outside the cycle. Hence every component of $Q-\{R_1,\dots,R_k\}$ is a path.

We will use $Q_R$ to construct flows on $(R_1^+,R_1),\dots,(R_k^+,R_k)$ using \cref{lem:remaining-extension}. Recall, $Q_R$ suppresses or deletes the cut-piece vertices. Thus, we must choose our flows of $(R_j^+,R_j)$, in a special order that allows us to extend them over the cut-pieces. Before explaining this ordering, we first verify the cut condition in \cref{lem:remaining-extension} for each $R_j$. Observe that $|\partial_G(Y)|\geq 3$ for every nonempty set $Y\subseteq R_j$ and every $j\in\{1,\dots,k\}$. Indeed, if $|\partial_G(Y)|\leq 2$, then $|\partial_G(Y)|\in\{1,2\}$ since $G$ is connected and $Y$ is a proper subset of $V(G)$. An inclusion-minimal nonempty set $X\subseteq Y$ with $|\partial_G(X)|\in\{1,2\}$ would then be a cut-piece disjoint from $P_1,\dots,P_m$, contradicting the maximality of the cut-piece partition. 

We still must choose the sets $D,H,L$ at each $R_j$ and to find the edge-disjoint paths required by \cref{lem:remaining-extension}. These choices must ensure that the flows we obtain on $R_j$ can be extended over the cut-pieces. We therefore first determine which boundary values can be realized together along a path of cut-pieces. Let $C$ be a component of $Q-\{R_1,\dots,R_k\}$, and let $B_1,\dots,B_\ell$ be its cut-pieces in the order of the path. Since $Q$ is connected and each $B_i$ has degree at most two in $Q$, one or two edges of $Q$ join $C$ to $\{R_1,\dots,R_k\}$. We use the same notation for these edges and the corresponding edges of $G$. The following claim describes which values we can assign to these edges and still extend the flow over $B_1,\dots,B_\ell$.

\begin{claim}\label{cl:path-values}
Let $e$ be an edge joining $C$ to $\{R_1,\dots,R_k\}$, and fix a light value $s$ on $e$.
\begin{enumerate}
    \item If $e$ is the only such edge, then we can choose nowhere-zero $8$-flows on $(B_1^+,B_1),\dots,(B_\ell^+,B_\ell)$ that agree on every edge joining consecutive cut-pieces and give $e$ value $s$.
    \item If a second edge $f$ joins $C$ to $\{R_1,\dots,R_k\}$, then with value $s$ fixed on $e$, there is a light value $t$ such that the flow value pairs $(s,t)$, $(s,-6)$, and $(s,6)$ can each be realized on $(e,f)$.
\end{enumerate}
\end{claim}

\begin{proofc}
Number the cut-pieces in the order of their path so that $e$ meets $B_1$, and give $e$ value $s$. As in the path case above, apply Lemma~\ref{lem:piece-extension}(3) to $B_1,\dots,B_{\ell-1}$ in order, each time keeping the light value already assigned to one boundary edge and obtaining a light value on the edge joining $B_i$ to $B_{i+1}$. Thus, when we reach $B_\ell$, one of its boundary edges already has a light value. If $\ell=1$, this is simply the value $s$ on $e$.

If $e$ is the only edge joining $C$ to $\{R_1,\dots,R_k\}$, then $B_\ell$ has only one boundary edge, and Lemma~\ref{lem:piece-extension}(1) gives a flow with the value already assigned to that edge. If there is a second edge $f$, then $f$ is the other boundary edge of $B_\ell$. Keeping the light value already assigned at $B_\ell$, we can use Lemma~\ref{lem:piece-extension}(3) to obtain some light value $t$ on $f$, or Lemma~\ref{lem:piece-extension}(2) to prescribe either $-6$ or $6$ on $f$. In each case the flows agree on every edge joining consecutive cut-pieces, as desired.
\end{proofc}

\begin{figure}[h!]
    \centering
    \begin{tikzpicture}[line cap=round,line join=round]
\definecolor{threecycleblue}{HTML}{164C91}
\tikzset{
    tc selected/.style={draw=black,line width=1.55pt},
    tc omitted/.style={draw=black!38,line width=.65pt,dash pattern=on 1.7pt off 1.7pt},
    tc chord/.style={draw=threecycleblue,line width=1.05pt,dash pattern=on 3pt off 2pt},
    tc label/.style={font=\small,inner sep=1pt},
    tc heading/.style={font=\large,inner sep=0pt}
}
\newcommand{\tcVertices}{%
    \coordinate (v1) at (0,1.02);
    \coordinate (v2) at (-1.15,-.80);
    \coordinate (v3) at (0,-.14);
    \coordinate (v4) at (1.15,-.80);
    \coordinate (v5) at (0,-.80);
}
\newcommand{\tcDots}{%
    \foreach \v in {1,...,5} \fill (v\v) circle[radius=1.65pt];
}
\newcommand{\tcEdges}[2]{%
    \foreach \a/\b in {#2} \draw[#1] (v\a)--(v\b);
}
\newcommand{\tcPanel}[4]{%
    \begin{scope}[shift={(#1,#2)}]
        \tcVertices
        \node[tc heading] at (0,1.45) {$#3$};
        \tcEdges{tc omitted}{1/2,2/3,3/4,4/5,1/3,2/5,1/4}
        \tcEdges{tc selected}{#4}
        \tcDots
    \end{scope}
}
\begin{scope}[yshift=-1.20cm]
    \tcVertices
    \node[tc heading] at (0,2.0) {$Q_R$};
    \tcEdges{tc selected}{1/2,2/3,3/4,4/5}
    \tcEdges{tc chord}{1/3,2/5,1/4}
    \tcDots
    \node[tc label,above=2pt] at (v1) {$R_1$};
    \node[tc label,below left=0pt] at (v2) {$R_2$};
    \node[tc label,above right=0pt] at (v3) {$R_3$};
    \node[tc label,below right=0pt] at (v4) {$R_4$};
    \node[tc label,below=2pt] at (v5) {$R_5$};
    \node[tc label,text=threecycleblue] at (-.15,.41) {$e$};
    \node[tc label,text=threecycleblue] at (-.55,-1.10) {$f$};
    \node[tc label,text=threecycleblue] at (.72,.19) {$g$};
    \draw[tc selected] (-.94,-2)--(-.49,-2);
    \node[font=\small,anchor=west] at (-.38,-2.0) {Tree $T$};
\end{scope}
\draw[black!24,line width=.5pt] (1.99,1.58)--(1.99,-3.97);

\tcPanel{3.74}{0}{E(C_e)}{1/2,2/3,1/3}
\tcPanel{7.00}{0}{E(C_f)}{2/3,3/4,4/5,2/5}
\tcPanel{10.26}{0}{E(C_e)\mathbin{\triangle}E(C_f)}{1/2,1/3,2/5,4/5,3/4}

\tcPanel{3.74}{-3.04}{E(C_e)\mathbin{\triangle}E(C_f)}{1/2,1/3,2/5,4/5,3/4}
\tcPanel{7.00}{-3.04}{E(C_g)}{1/2,2/3,3/4,1/4}
\tcPanel{10.26}{-3.04}{A}{1/3,2/3,2/5,4/5,1/4}
\foreach \row in {0,-3.04} {
    \node[font=\Large] at (5.37,\row) {$\bigtriangleup$};
    \node[font=\Large] at (8.63,\row) {$=$};
}
\end{tikzpicture}
    \caption{The solid edges of $Q_R$ form the spanning tree $T$, and the edges $e,f,g$ outside $T$ give the cycles $C_e,C_f,C_g$, respectively. The edge $R_2R_3$ belongs to all three cycles, so it disappears in the first symmetric difference and returns in the second. The edges $R_1R_2$ and $R_3R_4$ each occur twice and are the only edges of $F=Q_R-A$.}
    \label{fig:spanning-cycle-QR}
\end{figure}
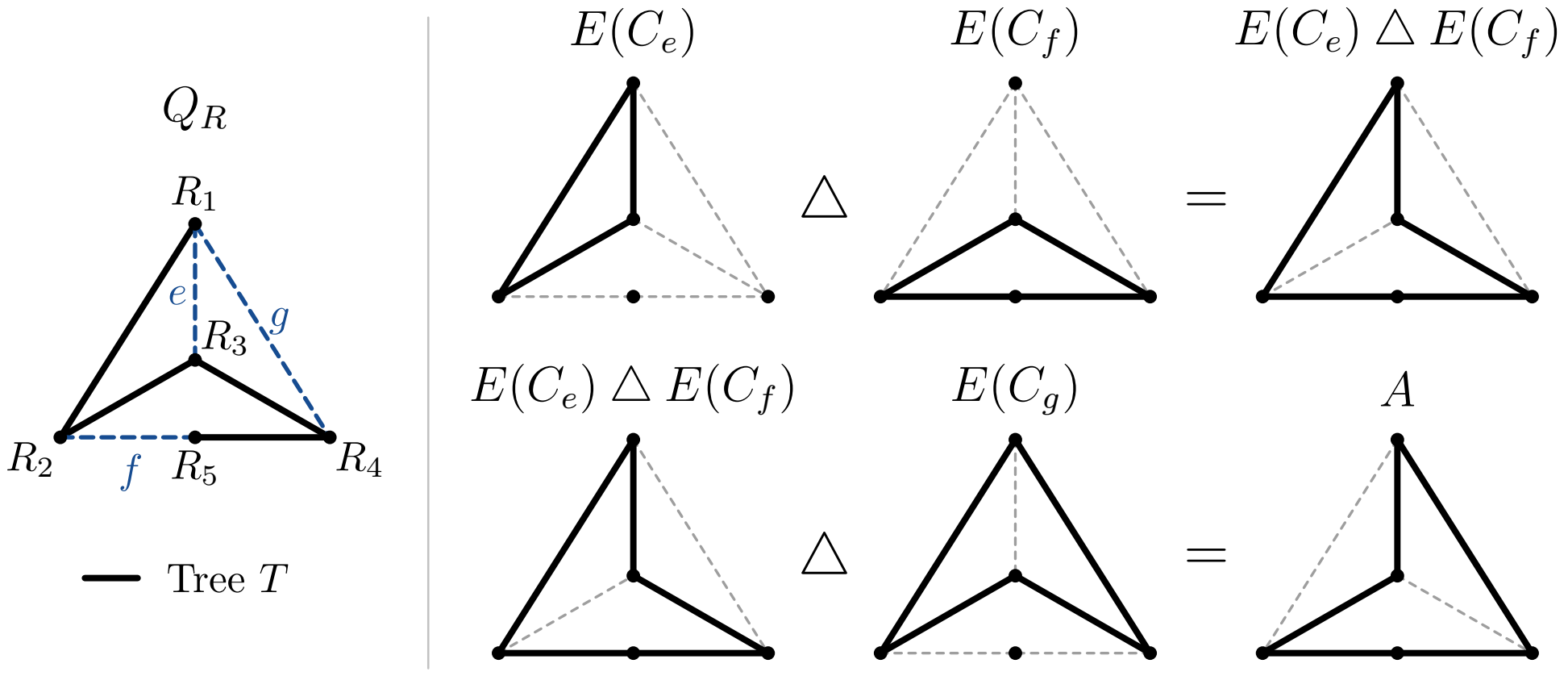

Guided by Claim~\ref{cl:path-values}(2), we will partition the edges of $Q_R$ into an even subgraph and a forest. On each path of cut-pieces represented by an edge of the even subgraph, we will choose one end to receive a heavy value and the other a light value. On each path represented by a forest edge, both ends will receive light values, and rooting each tree will let us choose a value at one end before determining a compatible value at the other. To this end, choose a spanning tree $T$ of $Q_R$. For each edge $e\in E(Q_R)\setminus E(T)$, let $C_e$ be the unique cycle in $T+e$, where a loop is a cycle of length one. Let
\[
A=\mathop{\bigtriangleup}_{e\in E(Q_R)\setminus E(T)} E(C_e).
\]
Thus $A$ consists of the edges of $Q_R$ that belong to an odd number of the cycles $C_e$. Since each cycle has even degree at every vertex, every vertex also has even degree in the subgraph with edge set $A$. Moreover, each edge $e\in E(Q_R)\setminus E(T)$ belongs to $C_e$ and to no other cycle in the family, since $e$ is the only edge of $C_e$ outside $T$. Thus every edge outside $T$ belongs to $A$, so every edge of $F=Q_R-A$ lies in $T$. Since $T$ is a tree, $F$ is a forest (see \cref{fig:spanning-cycle-QR}).

Since $R_1,\dots,R_k$ are the vertex sets of the components of $G-\bigcup_{i=1}^m P_i$, no edge of $Q$ joins two of them directly. Thus each edge of $A$ represents a path of cut-pieces with a boundary edge of $G$ at each end. We will choose one of these two boundary edges to be heavy and the other to be light. For example, consider a path $R_1,B_1,B_2,R_2$ in $Q$, and let $e$ be the edge of $G$ joining $R_1$ to $B_1$ and $f$ the edge joining $B_2$ to $R_2$. Suppose we choose $e$ to be heavy and $f$ to be light. If the flows on $R_1^+$ and $R_2^+$ give $e$ value $-6$ and $f$ value $2$, then Claim~\ref{cl:path-values}(2), applied from the $R_2$ end, lets us extend these values over $B_2$ and $B_1$. The same argument works for any heavy value on $e$ and any light value on $f$.

In our example, choosing $f$ to be light lets us extend the flow along the path of cut-pieces when $e$ is heavy. To apply Lemma~\ref{lem:remaining-extension} at $R_1$, we also need a light edge $g\in\partial(R_1)$ to pair with $e$ and a path in $G[R_1]$ joining their endpoints in $R_1$. If several edges at $R_1$ are heavy, they need distinct light partners, and the paths joining the pairs must be edge-disjoint. We therefore first construct these pairs at each $R_i$ and then choose which edge of each pair will be heavy.

\textbf{Pairing up the boundary edges from $A$ by edge-disjoint paths.} Fix $R\in\{R_1,\dots,R_k\}$. For each edge of $Q_R[A]$ incident with $R$, consider the corresponding path of cut-pieces and take its boundary edge at $R$. If the edge is a loop at $R$, take both boundary edges at $R$. Let $M_R$ be the set of boundary edges obtained in this way. Then $|M_R|=\deg_{Q_R[A]}(R)$ is even.

Fix a spanning tree $T_R$ of $G[R]$. Since $|M_R|$ is even, we can pair the edges of $M_R$. For each pair, take the unique path in $T_R$ joining the endpoints in $R$ of its two edges. If the endpoints coincide, this path has length zero. Choose a pairing for which the sum of the lengths of these paths is as small as possible.

We claim that the paths are pairwise edge-disjoint. Suppose two of them share an edge $xy$. Then each component of $T_R-xy$ contains one endpoint of each path. Pair the two endpoints on the $x$ side with each other, and do the same on the $y$ side. On each side, the new path uses only edges of the two original paths. Since both original paths used $xy$, the sum of the lengths decreases by at least two, contradicting our choice of the pairing.

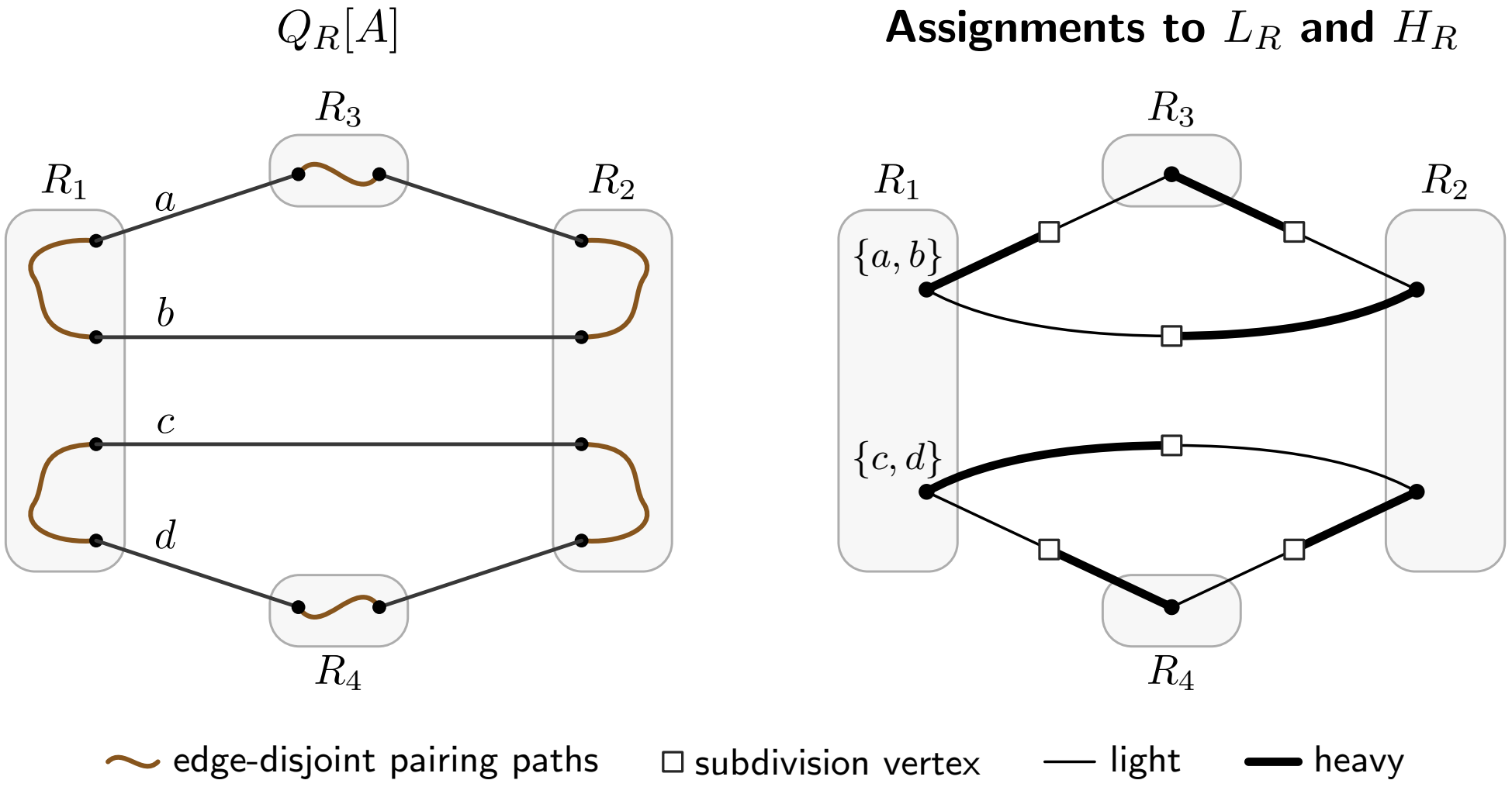
\begin{figure}[h!]
    \centering
    \begin{tikzpicture}[line cap=round,line join=round,font=\small]
\definecolor{assignmentbrown}{HTML}{87551D}
\tikzset{
    region/.style={rounded corners=7pt,fill=black!3,draw=black!32,line width=.55pt},
    original/.style={draw=black!78,line width=.9pt},
    pair path/.style={draw=assignmentbrown,line width=1.15pt},
    heavy/.style={draw=black,line width=2pt},
    light/.style={draw=black,line width=.65pt},
    midpoint/.style={rectangle,inner sep=0pt,minimum size=4.6pt,draw=black!85,fill=white,line width=.6pt},
    heading/.style={font=\sffamily\bfseries\normalsize,inner sep=0pt},
    label/.style={inner sep=1pt}
}
\newcommand{\assignmentRegions}{%
    \foreach \x/\i in {0/1,4.6/2}{
        \draw[region] (\x-.50,-1.52) rectangle (\x+.50,1.52);
        \node[label,above] at (\x,1.57) {$R_\i$};
    }
    \foreach \side/\i in {1/3,-1/4}{
        \draw[region] (1.72,1.55*\side) rectangle (2.88,2.15*\side);
        \node[label] at (2.30,2.37*\side) {$R_\i$};
    }
}
\begin{scope}
    \node[heading] at (2.30,3.03) {$Q_R[A]$};
    \assignmentRegions
    \foreach \x/\inward in {0/1,4.6/-1}{
        \foreach \side in {1,-1}{
            \draw[pair path] (\x+.26*\inward,1.26*\side)
                .. controls (\x-.04*\inward,1.29*\side) and (\x-.38*\inward,1.17*\side) .. (\x-.27*\inward,.96*\side)
                .. controls (\x-.14*\inward,.78*\side) and (\x-.30*\inward,.46*\side) .. (\x+.26*\inward,.45*\side);
            \foreach \y in {1.26,.45} \fill (\x+.26*\inward,\y*\side) circle[radius=1.65pt];
        }
    }
    \foreach \side in {1,-1}{
        \draw[original] (.26,1.26*\side) -- (1.96,1.82*\side);
        \draw[pair path] (1.96,1.82*\side) .. controls (2.16,2.11*\side) and (2.44,1.53*\side) .. (2.64,1.82*\side);
        \draw[original] (2.64,1.82*\side) -- (4.34,1.26*\side);
        \foreach \x in {1.96,2.64} \fill (\x,1.82*\side) circle[radius=1.65pt];
        \draw[original] (.26,.45*\side) -- (4.34,.45*\side);
    }
    \foreach \y/\s in {1.42/a,.45/b,-.45/c,-1.42/d}
        \node[label,above=1.5pt] at (.84,\y) {$\s$};
\end{scope}
\begin{scope}[xshift=7.0cm]
    \node[heading] at (2.30,3.03) {Assignments to $L_R$ and $H_R$};
    \assignmentRegions
    \foreach \side/\first/\second in {1/heavy/light,-1/light/heavy}{
        \coordinate (l) at (.24, .85*\side);
        \coordinate (r) at (4.36,.85*\side);
        \coordinate (v) at (2.30,1.82*\side);
        \coordinate (mleft) at (1.27,1.335*\side);
        \coordinate (mright) at (3.33,1.335*\side);
        \coordinate (mdirect) at (2.30,.46*\side);
        \draw[\first] (l)--(mleft);     \draw[\second] (mleft)--(v);
        \draw[\first] (v)--(mright);    \draw[\second] (mright)--(r);
        \draw[\first] (r) .. controls +(-.55,-.31*\side) and +(.68,0) .. (mdirect);
        \draw[\second] (mdirect) .. controls +(-.68,0) and +(.55,-.31*\side) .. (l);
        \foreach \p in {mleft,mright,mdirect} \node[midpoint] at (\p) {};
        \foreach \p in {l,v,r} \fill (\p) circle[radius=1.9pt];
    }
    \node[font=\footnotesize,inner sep=1pt] at (0,1.12) {$\{a,b\}$};
    \node[font=\footnotesize,inner sep=1pt] at (0,-.58) {$\{c,d\}$};
\end{scope}
\matrix[anchor=center,inner sep=0pt,column sep=15pt,ampersand replacement=\&,font=\sffamily\footnotesize] at (5.80,-3.12) {
    \draw[pair path] (0,0) .. controls (.13,.13) and (.29,-.13) .. (.42,0);
    \node[anchor=west] at (.54,0) {edge-disjoint pairing paths}; \&
    \node[midpoint] at (0,0) {};
    \node[anchor=west] at (.18,0) {subdivision vertex}; \&
    \draw[light] (0,0)--(.42,0);
    \node[anchor=west] at (.54,0) {light}; \&
    \draw[heavy] (0,0)--(.42,0);
    \node[anchor=west] at (.54,0) {heavy}; \\
};
\end{tikzpicture}
    \caption{The wavy paths show the chosen pairs at each $R_i$. On the right, each pair gives one vertex, and each white square subdivides an edge of $A$. The heavy and light edges alternate around each of the two $6$-cycles.}
    \label{fig:edge-assignments}
\end{figure}

\textbf{Assigning heavy and light edges.} We now decide which edge of each pair in $M_R$ will be heavy. Subdivide each edge of $Q_R[A]$ once, so that the two edges created by the subdivision correspond to the two boundary edges of the path of cut-pieces. At each $R$, split $R$ into one vertex for each pair in $M_R$, keeping the two ends of each pair at the same vertex. For example, in \cref{fig:edge-assignments}, the pairs at $R_1$ are $\{a,b\}$ and $\{c,d\}$, so $R_1$ splits into two vertices, one for each pair.

Each vertex in the resulting graph has degree two, and each edge joins a vertex corresponding to a pair to a subdivision vertex. Thus each component is an even cycle. On each cycle, choose any edge to be heavy and then alternate light and heavy as we go around the cycle. Since the cycle has even length, the last edge is light and the first edge is heavy.

For each $R$, let $H_R$ consist of the edges of $M_R$ assigned to be heavy. At the vertex corresponding to each pair, one edge is heavy and the other is light, so each edge of $H_R$ has a light partner in $M_R$ that will belong to $L_R$. At each subdivision vertex, one edge is heavy and the other is light, so the corresponding path of cut-pieces has a heavy boundary edge at one end and a light boundary edge at the other. For example, in \cref{fig:edge-assignments}, choosing $a$ to be heavy at $R_1$ forces its partner $b$ to be light. Following the path of cut-pieces from $b$ to $R_2$, we see that its boundary edge at $R_2$ must then be heavy.

It remains to assign the boundary edges corresponding to the edges of $F$. For each such edge, we want both boundary edges of its path of cut-pieces to be light. Root each tree of $F$. If $R$ is a root, set $D_R=\varnothing$. Otherwise, let $S$ be the parent of $R$ and consider the path of cut-pieces represented by the edge $SR$. Put its boundary edge at $S$ in $L_S$, and let $D_R=\{d_R\}$, where $d_R$ is its boundary edge at $R$. We make this choice so that once the flow on $S$ gives a light value at its end of the path, Claim~\ref{cl:path-values}(2) lets us choose a compatible light value to prescribe on $d_R$. Finally, for each $R$, let $L_R=\partial(R)\setminus(H_R\cup D_R)$. This also puts the boundary edge of every path of cut-pieces with just one boundary edge in the corresponding $L_R$. 

Finally, since $|\partial(R)|\geq 3$ and each edge in $H_R$ has a distinct partner in $L_R$, we have $|D_R\cup L_R|\geq 2$. Thus all the hypotheses of \cref{lem:remaining-extension} are satisfied at each $R$.

\noindent\textbf{Extending the flow over the cut-pieces.} We work from the root of each tree of $F$ towards its leaves. For each root $R$, we have $D_R=\varnothing$, so there is no boundary value to prescribe. Since each edge in $H_R$ has a distinct partner in $L_R$ and the paths joining these pairs in $G[R]$ are edge-disjoint, we may apply \cref{lem:remaining-extension} to obtain a nowhere-zero $8$-flow $\varphi_R$ on $(R^+,R)$.

Now suppose that $\varphi_R$ has been chosen and that $S$ is a child of $R$. Let $C$ be the path of cut-pieces represented by $RS$, and let $e$ and $f$ be its boundary edges at $R$ and $S$, respectively. Since $e\in L_R$, the value $s=\varphi_R(e)$ is light. By Claim~\ref{cl:path-values}(2), we can choose a light value $t$ and compatible flows on the cut-pieces of $C$ that give $e$ value $s$ and $f$ value $t$. Since $D_S=\{f\}$, we may now prescribe $t$ on $f$ and apply \cref{lem:remaining-extension} to obtain a nowhere-zero $8$-flow $\varphi_S$ on $(S^+,S)$ with $\varphi_S(f)=t$. Continuing in this way gives a flow on each $(R_i^+,R_i)$ and compatible flows on the cut-pieces of every path represented by an edge of $F$.

For each path of cut-pieces represented by an edge of $A$, the flows already chosen give a light value at one end and a heavy value at the other. Applying Claim~\ref{cl:path-values}(2) from the light end gives compatible flows on the cut-pieces with these two values. Finally, if a path of cut-pieces has just one boundary edge, that edge belongs to $L_R$ at its end $R$, so its value is light. Claim~\ref{cl:path-values}(1) lets us extend this value over the path.

The flows now agree on every edge joining two parts of the partition. Gluing them gives a nowhere-zero integer $8$-flow on $G$. This contradicts that $G$ is a counterexample and completes the proof.

\noindent\textbf{Declaration of AI use.} ChatGPT and Claude helped us discover the initial proof ideas, which we developed into the argument presented here. We also used these tools to assist with the Lean formalization, figure creation, proofreading and editing of the manuscript. We take full responsibility for the proof and the contents of the manuscript.

\appendix
\section{A short proof for $3$-edge-connected signed graphs}

A fundamental theorem used in our proof states that every \(3\)-edge-connected flow-admissible signed graph admits a nowhere-zero integer \(8\)-flow; this theorem is due to DeVos, Nurse, and \v{S}\'amal~\cite{DNS}. In this appendix, we present a much shorter proof using the same techniques as in our lifting lemmas.

\begin{theorem*}[DeVos, Nurse, and \v{S}\'amal~\cite{DNS}]\label{appendix-3ec}
Every 3-edge-connected flow-admissible signed graph $G$ has a nowhere-zero $8$-flow.
\end{theorem*}

\begin{proof}
    By \cref{thm:DeVosetal}, \(G\) admits a nowhere-zero \(\mathbb{Z}_2\times\mathbb{Z}_3\)-flow \((f_1,f_2)\) such that \(f_1(e)=1\) on an even number of negative edges \(e\). Applying the group isomorphism \(\mathbb{Z}_2\times\mathbb{Z}_3\to\mathbb{Z}_6\) given in the following table to each edge value, we obtain a nowhere-zero \(\mathbb{Z}_6\)-flow \(\psi\) on \(G\). Since \(\psi(e)\) is odd precisely when \(f_1(e)=1\), an even number of negative edges have odd \(\psi\)-value.
\[
\begin{array}{c|cccccc}
  a       & 0     & 1     & 2     & 3     & 4     & 5     \\ \hline
  \psi(a) & (0,0) & (1,1) & (0,2) & (1,0) & (0,1) & (1,2)
\end{array}
\]

We construct an auxiliary bidirected graph $J$ as follows (see the Figure~\ref{fig:k4-flow} for an example).

\begin{enumerate}
    \item Subdivide each positive edge \(e\), directed from \(x\)
    to \(y\), with a new vertex \(s_e\). Make every edge of the
    resulting graph \(J\) negative and direct both ends outward.

    \item Set \(\psi'(xs_e)=\psi(e)\) and
    \(\psi'(s_ey)=-\psi(e)\). For each original negative edge \(g\),
    keep its value if its bidirection was already outward and
    negate its value if its bidirection was reversed.
\end{enumerate}

\begin{figure}[h!]
  \centering
  \includegraphics[width=.4\textwidth]{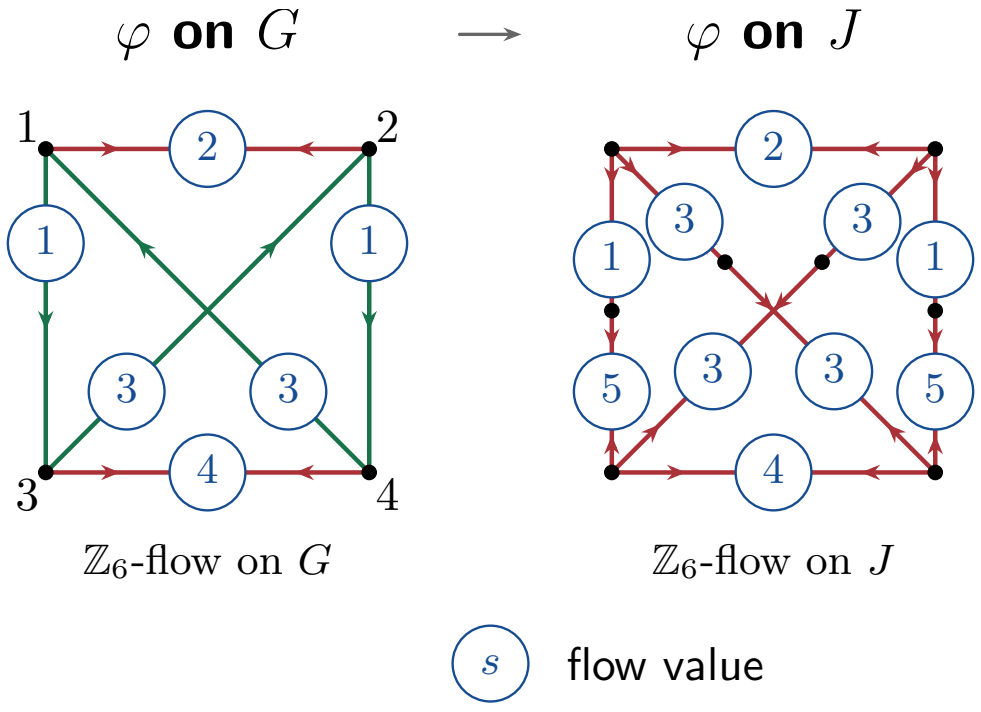}
  \caption{From $G$ to $J$}
  \label{fig:k4-flow}
\end{figure}

For every edge $e=xy$, we define $a(e)$ and $u(e)$ be the least and greatest integers in $\{\pm1,\dots, \pm7\}$ that are congruent to modulo 6. Clearly, we have $a(e)\leq -2$ and $u(e)\geq 2$. Put $m_e = (u(e) - a(e))/6$.

We construct an auxiliary multigraph $K$ with $V(K)=V(J)$ by replacing each edge $e\in E(J)$ with $m_e$ parallel copies. For each $v\in V(K)$, set
\[d(v)=-\frac{1}{6}\sum_{e\ni v}a(e),\]
where the sum counts both ends of a loop. Since $\psi$ satisfies flow conservation modulo $6$ at each vertex, $d(v)$ is an integer.

Suppose that $K$ contains a $d$-factor $F$. For each $e\in E(J)$, let $j(e)$ be the number of copies of $e$ in $F$, and set
\[\psi'(e)=a(e)+6j(e).\]
We claim that $\psi'$ is a nowhere-zero integer $8$-flow on $J$. Indeed, at each vertex $v$, we have
\[\sum_{e\ni v}\psi'(e)=-6d(v)+6\deg_F(v)=0.\]
Moreover, since $0\leq j(e)\leq m_e$, we have $a(e)\leq\psi'(e)\leq u(e)$ and $\psi'(e)\equiv\psi(e)\not\equiv 0\pmod{6}$. It therefore remains to verify the conditions of Tutte's factor theorem for $K$ and $d$. See \cref{fig:k4-lift} for an illustration.

\begin{figure}[htbp]
  \centering
  \includegraphics[scale=0.99]{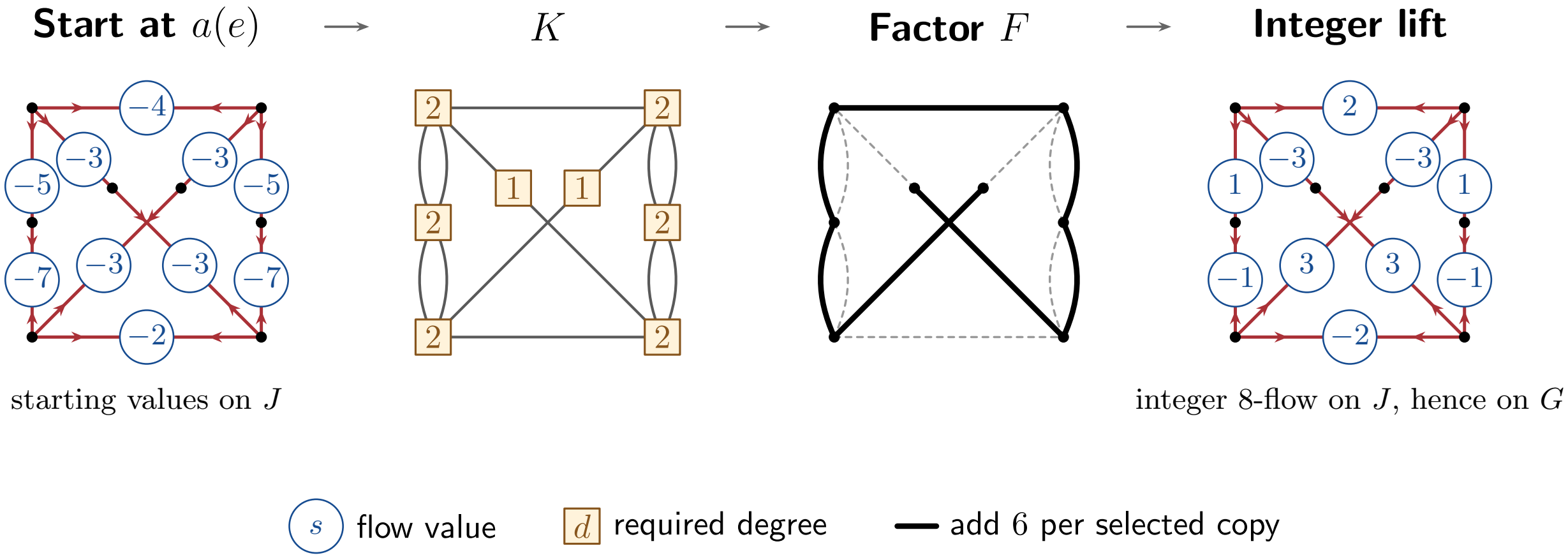}
  \caption{Example of the construction for \cref{appendix-3ec}.}
  \label{fig:k4-lift}
\end{figure}

\begin{claim}\label{claim:appendix-factor}
\(K\) contains a \(d\)-factor.
\end{claim}

\begin{proofc}
Fix disjoint sets \(S,T\subseteq V(K)\). By \cref{thm:tutte}, it suffices to
show that
\[
    \eta(S,T):=\sum_{v\in S}d(v)+\sum_{v\in T}\bigl(\deg_{K-S}(v)-d(v)\bigr)
    -q(S,T)\ge 0,
\]
where \(q(S,T)\) counts the components \(C\) of \(K-(S\cup T)\) for which
\(d(C)+e_K(C,T)\) is odd. Here \(d(C)=\sum_{v\in V(C)}d(v)\), and \(e_K(C,T)\)
counts the edges of \(K\) joining \(C\) to \(T\), with multiplicity. We call
such a component \(C\) \emph{odd}.

We first show that \(\eta(S,T)\) is even. Exactly as in the proof of
Claim~\ref{claim:tuttes-conditions},
\[
    \eta(S,T)\equiv\sum_{v\in V(K)}d(v)\pmod 2 .
\]
Since every edge of \(J\) has two ends, a loop counting twice at its vertex,
\[
    \sum_{v\in V(K)}d(v)=-\frac16\sum_{v}\sum_{e\ni v}a(e)
    =-\frac13\sum_{e\in E(J)}a(e).
\]
Put \(N=\sum_{e\in E(J)}a(e)\). Since the left-hand side is an integer,
\(N=3k\) with \(k=-\sum_v d(v)\), and \(k\equiv3k=N\pmod2\). Moreover,
\(a(e)\equiv\psi'(e)\pmod 6\), so \(a(e)\) is odd exactly when \(\psi'(e)\) is
odd. The two edges of \(J\) at a subdivision vertex carry the residues \(r\)
and \(-r\), which have the same parity. The remaining edges of \(J\) are the
negative edges of \(G\), with values of the same parity as under \(\psi\).
Hence
\begin{equation}\label{eq:appendix-parity}
    \eta(S,T)\equiv\sum_{v}d(v)\equiv
    \#\{e\in E(G)\text{ negative}:\psi(e)\text{ odd}\}\equiv0\pmod 2,
\end{equation}
by the choice of \(\psi\). Thus it suffices to show that \(\eta(S,T)\ge-1\).

\noindent\textbf{Case 1.} \(S=T=\varnothing\).

Since \(G\) is connected, so is \(J\), and every edge of \(J\) has at least
one copy in \(K\). Hence \(K\) is connected and is the only component of
\(K-(S\cup T)\). Thus \(\eta(S,T)=-q(S,T)\ge-1\).

\noindent\textbf{Case 2.} \(S\cup T\ne\varnothing\).

For each odd component \(C\), we will find a contribution of at least \(1\)
to the left-hand side of Tutte's inequality, and these contributions will be
distinct for distinct odd components.

Consider an edge \(e\) of \(J\) joining a component of \(K-(S\cup T)\) to \(S\cup T\). If \(e\) joins the component to \(s\in S\), it contributes \(-a(e)/6\) to \(d(s)\). If \(e\) joins the component to \(t\in T\), it contributes \(-a(e)/6\) to \(d(t)\), and all \(m_e\) copies of \(e\) contribute to \(\deg_{K-S}(t)\). Its contribution to \(\deg_{K-S}(t)-d(t)\) is therefore
\[
    m_e-\frac{-a(e)}6=\frac{u(e)}6 .
\]
Since \(-a(e)\ge2\) and \(u(e)\ge2\), such an edge contributes at least \(1/3\). Every edge of \(J\) leaving a component has its other end in \(S\cup T\), since it has at least one copy in \(K\).

The remaining edges contribute nonnegatively. An edge between \(S\) and \(T\) contributes \(-a(e)/6+a(e)/6=0\), since deleting \(S\) removes all its copies. An edge with both ends in \(S\) contributes \(-2a(e)/6\ge0\), and an edge with both ends in \(T\) contributes \(2u(e)/6\ge0\), including when \(e\) is a loop. An edge with no end in \(S\cup T\) contributes nothing.

Now fix an odd component \(C\) of \(K-(S\cup T)\). There are three types of
component.

\noindent\textit{Type 1.} \emph{\(C\) consists of a single subdivision vertex \(s\).} Exactly as in Type~2 of the proof of Claim~\ref{claim:tuttes-conditions}, the two edges of \(J\) at \(s\) have the same multiplicity \(m\ge1\), and \(d(s)=m\). Since \(C\) is odd, both edges go to \(S\) or both go to \(T\), and in either case they contribute \(m\ge1\) for \(C\).

\noindent\textit{Type 2.} \emph{\(C\) contains an original vertex, and \(Y=V(C)\cap V(G)\neq V(G)\).} As in Type~1 of the proof of Claim~\ref{claim:tuttes-conditions}, \(G[Y]\) is connected, and each edge of \(\partial_G(Y)\), followed in \(J\) from its end in \(Y\), gives a distinct edge joining \(C\) to \(S\cup T\). Since \(G\) is \(3\)-edge-connected, \(|\partial_G(Y)|\ge3\), so \(C\) receives at least \(1\).

\noindent\textit{Type 3.} \emph{\(Y=V(C)\cap V(G)=V(G)\).} Then \(S\cup T\) is a nonempty set of subdivision vertices. Let \(s\in S\cup T\). Both neighbors of \(s\) are original vertices, hence in \(C\), so both edges at \(s\) join \(C\) to \(S\cup T\). As in Type~1, they contribute \(m\ge1\) for \(C\).

These types exhaust the possibilities, since no two subdivision vertices are adjacent. Each edge used above joins \(S\cup T\) to the odd component for which it was chosen, so no contribution is used for two odd components. Since all other contributions are nonnegative, every odd component is paid for, and \(\eta(S,T)\ge0\) in Case~2.

In both cases \(\eta(S,T)\ge-1\). By \eqref{eq:appendix-parity}, \(\eta(S,T)\) is even, so \(\eta(S,T)\ge0\). Thus Tutte's inequality holds for all disjoint \(S,T\subseteq V(K)\), and \cref{thm:tutte} gives a \(d\)-factor \(F\) of \(K\).
\end{proofc}

Hence, by Claim \ref{claim:appendix-factor}, \(\psi'\) is a nowhere-zero \(8\)-flow on \(J\). Contracting each subdivided edge back to \(e\), and undoing the reversals made in step~2, yields a nowhere-zero \(8\)-flow on \(G\).
\end{proof}

\end{document}


\begin{tikzpicture}[line cap=round,line join=round]
\definecolor{positive}{HTML}{19734A}
\definecolor{negative}{HTML}{AA3137}
\definecolor{valueblue}{HTML}{164C91}
\definecolor{degreeink}{HTML}{87551D}
\definecolor{degreefill}{HTML}{FFF3DB}

\tikzset{
    ordinary/.style={draw=black!65,line width=.8pt},
    selected/.style={draw=black,line width=1.65pt},
    omitted/.style={draw=black!40,line width=.65pt,dash pattern=on 1.7pt off 1.7pt},
    positive edge/.style={draw=positive,line width=.95pt,postaction={decorate},
        decoration={markings,mark=at position .56 with {\arrow{Stealth[length=4pt,width=3.2pt]}}}},
    late positive edge/.style={draw=positive,line width=.95pt,postaction={decorate},
        decoration={markings,mark=at position .72 with {\arrow{Stealth[length=4pt,width=3.2pt]}}}},
    negative edge/.style={draw=negative,line width=.95pt,postaction={decorate},
        decoration={markings,
            mark=at position .23 with {\arrow{Stealth[length=4pt,width=3.2pt]}},
            mark=at position .77 with {\arrowreversed{Stealth[length=4pt,width=3.2pt]}}}},
    value/.style={circle,draw=valueblue,text=valueblue,fill=white,line width=.5pt,
        minimum size=16pt,inner sep=0pt,text width=14pt,align=center,
        text height=1.15ex,text depth=.20ex,font=\footnotesize},
    degree/.style={rectangle,draw=degreeink,text=degreeink,fill=degreefill,line width=.6pt,
        minimum size=10.5pt,inner sep=0pt,font=\small},
    letter/.style={text=black,font=\small,inner sep=.5pt},
    heading/.style={text=black,font=\sffamily\bfseries\large,inner sep=0pt}
}

\newcommand{\kfVertices}{%
    \coordinate (v1) at (-1.2,1.2);  \coordinate (v2) at (1.2,1.2);
    \coordinate (v3) at (-1.2,-1.2); \coordinate (v4) at (1.2,-1.2);
    \coordinate (s13) at (-1.2,0);  \coordinate (s24) at (1.2,0);
    \coordinate (s41) at (-.36,.36); \coordinate (s32) at (.36,.36);
}
\newcommand{\kfGdots}{\foreach \v in {v1,v2,v3,v4} \fill (\v) circle[radius=1.65pt];}
\newcommand{\kfJdots}{\foreach \v in {v1,v2,v3,v4,s13,s24,s41,s32} \fill (\v) circle[radius=1.65pt];}
\newcommand{\kfSignedG}{%
    \draw[negative edge] (v1)--(v2); \draw[negative edge] (v3)--(v4);
    \draw[positive edge] (v1)--(v3); \draw[late positive edge] (v4)--(v1);
    \draw[late positive edge] (v3)--(v2); \draw[positive edge] (v2)--(v4);
    \kfGdots
}
\newcommand{\kfGvalues}[6]{%
    \node[value] at (0,1.2) {$#1$};    \node[value] at (0,-1.2) {$#2$};
    \node[value] at (-1.2,.5) {$#3$};  \node[value] at (.6,-.6) {$#4$};
    \node[value] at (-.6,-.6) {$#5$};  \node[value] at (1.2,.5) {$#6$};
}
\newcommand{\kfSignedJ}{%
    \foreach \u/\w in {v1/v2,v3/v4,v1/s13,s13/v3,v2/s24,s24/v4,v4/s41,s41/v1,v3/s32,s32/v2}
        \draw[negative edge] (\u)--(\w);
    \kfJdots
}
\newcommand{\kfJvalues}[9]{%
    \node[value] at (0,1.2) {$#1$};     \node[value] at (0,-1.2) {$#2$};
    \node[value] at (-1.2,.38) {$#3$};  \node[value] at (-1.2,-.6) {$#4$};
    \node[value] at (1.2,.38) {$#5$};   \node[value] at (1.2,-.6) {$#6$};
    \node[value] at (.45,-.45) {$#7$};  \node[value] at (-.66,.66) {$#8$};
    \kfJvaluesRest{#9}%
}
\newcommand{\kfJvaluesRest}[2]{%
    \node[value] at (-.45,-.45) {$#1$}; \node[value] at (.66,.66) {$#2$};
}
\newcommand{\kfCopygraph}[8]{%
    \draw[#1] (v1)--(v2); \draw[#2] (v3)--(v4);
    \foreach \u/\w in {v1/s13,s13/v3,s24/v2,v4/s24} {
        \draw[#3] (\u) to[bend right=24] (\w);
        \draw[#4] (\u) to[bend left=24] (\w);
    }
    \draw[#5] (v4)--(s41); \draw[#6] (s41)--(v1);
    \draw[#7] (v3)--(s32); \draw[#8] (s32)--(v2);
}

    \begin{scope}
        \kfVertices
        \node[heading] at (0,2.05) {Start at $a(e)$};
        \kfSignedJ \kfJvalues{-4}{-2}{-5}{-7}{-5}{-7}{-3}{-3}{-3}{-3}
    \end{scope}
    \begin{scope}[xshift=4.2cm]
        \kfVertices
        \node[heading] at (0,2.05) {$K$};
        \kfCopygraph{ordinary}{ordinary}{ordinary}{ordinary}{ordinary}{ordinary}{ordinary}{ordinary}
        \foreach \v/\n in {v1/2,v2/2,v3/2,v4/2,s13/2,s24/2,s41/1,s32/1} \node[degree] at (\v) {$\n$};
    \end{scope}
    \begin{scope}[xshift=8.4cm]
        \kfVertices
        \node[heading] at (0,2.05) {Factor $F$};
        \kfCopygraph{selected}{omitted}{selected}{omitted}{selected}{omitted}{selected}{omitted}
        \kfJdots
    \end{scope}
    \begin{scope}[xshift=12.6cm]
        \kfVertices
        \node[heading] at (0,2.05) {Integer lift};
        \kfSignedJ \kfJvalues{2}{-2}{1}{-1}{1}{-1}{3}{-3}{3}{-3}
    \end{scope}

    \foreach \a in {2.1,6.3,10.5}
        \draw[black!60,line width=.7pt,-{Stealth[length=3.8pt]}] (\a-.23,2.05)--(\a+.23,2.05);

    \begin{scope}[every node/.style={font=\footnotesize,anchor=base,inner sep=0pt}]
        \node at (0,-1.95) {starting values on $J$};
        \node at (12.6,-1.95) {integer $8$-flow on $J$, hence on $G$};
    \end{scope}
    \coordinate (panelsBottom) at (current bounding box.south);
    \matrix[anchor=north,inner sep=0pt,outer sep=0pt,column sep=20pt,
            ampersand replacement=\&,font=\sffamily\small]
        at ([yshift=-25pt]panelsBottom) {
        \node[value,anchor=center] (sKey) {$s$};
        \node[anchor=west] at ([xshift=4pt]sKey.east) {flow value}; \&
        \node[degree,anchor=center] (dKey) {$d$};
        \node[anchor=west] at ([xshift=4pt]dKey.east) {required degree}; \&
        \draw[selected] (0,0)--(.41,0);
        \node[anchor=west] at (.55,0) {add $6$ per selected copy}; \\
    };
\end{tikzpicture}